\documentclass[11pt]{article}
 
\usepackage[
  top=1in,
  bottom=1in,
  left=1in,
  right=1in
]{geometry}

\usepackage[T1]{fontenc}
\usepackage{lmodern}
\usepackage{amsmath,amssymb,amsfonts,amsthm,mathtools}
\usepackage{bbm,mathrsfs,bm}
\usepackage{comment,graphicx,booktabs,array}
\usepackage{microtype,enumitem}
\usepackage[numbers]{natbib}
\usepackage{algorithm}
\usepackage{algpseudocode} 
\usepackage{caption}
\usepackage[dvipsnames]{xcolor}
\usepackage{xcolor}

\usepackage[
    linktoc=page,
    colorlinks=true,
    allcolors=blue
]{hyperref} 

\allowdisplaybreaks[2]
\setlist{topsep=4pt,itemsep=3pt,leftmargin=*}
\numberwithin{equation}{section}

\theoremstyle{plain}
\newtheorem{theorem}{Theorem}[section]

\newtheorem{proposition}[theorem]{Proposition}
\newtheorem{lemma}[theorem]{Lemma}

\newtheorem{remark}[theorem]{Remark}
\newtheorem{definition}[theorem]{Definition}
\newtheorem{assumption}[theorem]{Assumption}
\newtheorem*{question*}{Question}
\newtheorem*{theoreminformal*}{Informal Theorem}

\newcommand{\R}{\mathbb R}
\newcommand{\E}{\mathbb E}
\newcommand{\PP}{\mathbb P}

\newcommand{\cC}{\mathcal C}
\newcommand{\cI}{\mathcal I}

\newcommand{\cH}{\mathcal H}
\newcommand{\cG}{\mathcal G}
\newcommand{\cF}{\mathcal F}

\newcommand{\op}{\mathrm{op}}

\newcommand{\KL}{D_{\mathrm{KL}}}
\newcommand{\sfQ}{\mathsf Q}

\newcommand{\supp}{\mathrm{supp}}

\newcommand{\calI}{\mathcal{I}}

\newcommand{\ba}{\mathbf{a}}
\newcommand{\bA}{\mathbf{A}}
\newcommand{\bb}{\mathbf{b}}

\newcommand{\bI}{\mathbf{I}}

\newcommand{\bM}{\mathbf{M}}

\newcommand{\bu}{\mathbf{u}}

\newcommand{\bv}{\mathbf{v}}

\newcommand{\bx}{\mathbf{x}}

\newcommand{\bepsilon}{\bm{\epsilon}}

\title{Quantile Randomized Kaczmarz with Logarithmic
 Subsample Size and Infinite-Horizon Convergence} 

\author{Junren Chen\,\thanks{Department of Statistics, Columbia University. (Emails: \texttt{jc6315@columbia.edu}; \texttt{my2550@columbia.edu})} \and Jingyi Liu\,\thanks{Department of Mathematics, UCLA. (Emails: \texttt{jingyiliu1015@math.ucla.edu}; \texttt{deanna@math.ucla.edu})}\and Deanna Needell\,\footnotemark[2] \and Ming Yuan\,\footnotemark[1]}
\date{\today}

\begin{document}
\maketitle

\begin{abstract}
    Quantile randomized Kaczmarz (QRK) for solving sparsely corrupted linear systems has received much research interest. Under quantiles computed from all the measurements, the original work \cite{haddock2022quantile} established infinite-horizon linear convergence guarantee. More recently,  \cite{cai2026subsample} showed that QRK using quantiles computed from $O(\log T/\log(1/\beta))$ subsamples, where $\beta$ is the corruption level, achieves linear convergence over the first $T$ iterations. Can a QRK algorithm combine \emph{the best of both worlds}, that is to achieve infinite-horizon linear convergence using a logarithmic subsample size? While this is not possible for the original QRK algorithm, we show that this can be achieved by a simple algorithmic modification. The main idea is to 
    compute the quantiles from a fixed family of size-$D$ subsets constructed from a uniform partition of all the $m$ measurements. It is shown that, under some assumptions on the measurement matrix, our algorithm with a \emph{logarithmic} subsample size $D=O(\log m/\log(1/\beta))$ achieves \emph{infinite-horizon} linear convergence. 
    We also establish a matching lower bound on the subsample size, showing that our algorithm with $D\le c\log m/\log(1/\beta)$ does not converge to the true solution. Numerical simulation results   and a real-data application to X-ray tomography are provided to corroborate our theoretical guarantees and demonstrate the efficacy of the proposed algorithm. 
\end{abstract}

\medskip

\noindent\textit{Keywords.} quantile randomized Kaczmarz,  corrupted linear systems, stochastic iterative methods, sampling, infinite-horizon convergence

\smallskip

 \noindent\textit{MSC Codes.} 65F10, 65F20, 68W20

\section{Introduction}
We study the problem of solving sparsely corrupted linear system
\begin{align}
     \bA\bx^\star + \bepsilon = \bb,\label{corruptedls}
\end{align}
where $\bA=[\ba_1,\ba_2,\cdots,\ba_m]^\top\in\R^{m\times n}$ is a known measurement matrix, $\bepsilon\in \R^m$ is an arbitrary $(\beta m)$-sparse vector for some small $\beta>0$, $\bb$ is the vector of the corrupted observations, and our goal is to find the unknown ground truth $\bx^\star\in \R^n$ from $(\bA,\bb)$. This has been a fundamental task in scientific computing, signal processing and machine learning \cite{golub2013matrix,candes2005decoding}.

Under extremely tall matrix $\bA$, it may not be possible to store the entire linear system. In such highly overdetermined setting, Kaczmarz methods \cite{karczmarz1937angenaherte} are practically appealing as they only need to access one row per iteration. Specifically, in solving the (uncorrupted) linear system $\bA\bx^\star=\bb$, the Kaczmarz algorithm iteratively projects the iterate onto the hyperplane associated with a chosen row, that is 
\begin{align}
    \bx_{k+1} = \bx_k - \frac{(\ba_j^\top \bx_k - b_j)\ba_j}{\|\ba_j\|_2^2}\nonumber
\end{align}
if the $j$-th row is chosen in the update of $\bx_k$.

While it is known that the convergence rate of the Kaczmarz algorithm depends on the row selection \cite{herman1993algebraic},  Strohmer and Vershynin \cite{strohmer2009randomized} introduced  randomized Kaczmarz (RK) which selects the rows randomly with probability proportional to their squared norms and converges linearly to the true solution for consistent linear systems (with full-column rank). See also \cite{needell2010randomized} for the stability of RK in noisy linear systems. However, RK does not solve the corrupted linear systems as in (\ref{corruptedls}), since a Kaczmarz update using a corrupted row can pull the iterate arbitrarily far from the solution (as formalised in Lemma \ref{lem:projrows}).

More recently, Haddock, Needell, Rebrova and Swartworth introduced a variant of RK---the Quantile randomized Kaczmarz (QRK)---for \emph{exactly} solving sparsely corrupted linear systems
\cite{haddock2022quantile}. 
Suppose the rows of $\bA$ have unit $\ell_2$ norm for simplicity, the detailed QRK algorithm is shown in Algorithm \ref{alg:original} below. As with RK, QRK also randomly selects a row $i_k$ for updating $\bx_k$. The main difference is that QRK additionally computes the quantile of the residuals over $D$ uniformly sampled rows (see the rows $j_{k,1},\cdots,j_{k,D}$ in Algorithm \ref{alg:original}), and uses row $i_k$ to update the $\bx_k$ only if the residaul at $i_k$-th row does not exceed the quantile. The intuition is to leverage the quantile statistics to avoid projections onto corrupted rows, or at least control the impact of such bad projections (see, e.g., \cite{haddock2022quantile,steinerberger2023quantile,haddock2026quantile}).


Nonetheless, the robustness comes at the cost of higher sampling and computational complexities in each iteration: each iteration of QRK needs to access $D+1$ rows and compute the corresponding residuals, in contrast to one row per iteration for RK. We shall refer to $D$ as the 
\emph{subsample size}.

How large must the subsample size $D $ be for the Algorithm to converge to $\bx^\star$? The original linear convergence guarantee of \cite{haddock2022quantile}, which is established under a class of random measurement matrices, requires quantiles computed from all the $m$ rows. 
In the following, 
we   briefly recap the main  result of \cite{haddock2022quantile}. To fix ideas we consider  $\bA$ with rows i.i.d. uniformly distributed over the Euclidean sphere $\mathbb{S}^{n-1}$, referred to as \emph{normalized Gaussian matrix} henceforth. We use $C,\,\{C_i\}_{i=0}^\infty,\,c,\,\{c_i\}_{i=0}^\infty$ to denote positive constants whose values may vary from line to line.

\begin{theorem}[Simplified statement of {\cite[Theorem 1.1]{haddock2022quantile}}]\label{thm:fullprevious}
Under normalized Gaussian matrix $\bA$ with $m\ge Cn$ and $\beta \le c$, with high probability, the QRK in Algorithm \ref{alg:original} using  $\underline{D=m}$ and sampling  without replacement satisfies 
\begin{align}
    \E\|\bx_k-\bx^\star\|_2^2\le \big(1-\frac{c_1}{n}\big)^k\|\bx_0-\bx^\star\|_2^2,\qquad \forall k\ge 0.\label{infinitecc}
\end{align}  
\end{theorem}

We emphasize that QRK with $D=m$ needs to access the entire linear system in each iteration, which entirely compromises the \emph{row-access} advantage of Kaczmarz methods. As such,  one seeks to reduce the  subsample size  $D$. 
The first result of this flavor was obtained by Haddock, Ma and Rebrova \cite{haddock2023subsampled}, which studied a QRK algorithm slightly different from Algorithm \ref{alg:original} and showed that $D=\lceil\alpha m\rceil$ suffices. A simplified version of their   result is as follows.

\begin{theorem}
    [Simplified statement of {\cite[Theorem 1]{haddock2023subsampled}}] \label{thm:linearprevious} Under normalized Gaussian matrix $\bA$ with $m\ge Cn$ and $\beta\le c$, with high probability, a slight variant of Algorithm \ref{alg:original} using $\underline{D=\lceil\alpha m\rceil}$ for some $\alpha>\max\{\frac{\beta}{1-q},\frac{\beta}{q}\}$ and sampling without replacement satisfies (\ref{infinitecc}).
\end{theorem} 

This result, however, does not fully settle the subsample size question. In fact, for   $\beta$ being a small universal constant, Theorem~\ref{thm:linearprevious} still requires a subsample size \emph{linear} in $m$. Unfortunately, accessing a constant fraction of the measurements per iteration remains prohibitively expensive in many applications. 

Can we further reduce the subsample size to $D\ll m$? The recent work of Cai, Chen, Ma and Wu 
\cite{cai2026subsample} gave an affirmative answer and showed that a \emph{logarithmic} subsample size of order $\frac{\log T}{\log(1/\beta)}$ is sufficient (and also necessary) for linear convergence over the first $T$ iterations.

\begin{theorem}
    [Simplified statement of {\cite[Theorems 3.1, 3.6]{cai2026subsample}}] \label{thm:logprevious}Fix the iteration horizon $T$. Under normalized Gaussian matrix $\bA$ with $m\ge Cn$ and $\beta\le c$, the QRK in Algorithm \ref{alg:original} using  $\underline{D \ge C_1  \log T/\log(1/\beta)}$ and sampling with replacement satisfies \[\|\bx_T-\bx^\star\|_2^2 \le \big(1-\frac{c_1}{n}\big)^T\|\bx_0-\bx^\star\|_2^2\]  with high probability. Conversely, under suitable scaling conditions on $(n,T,\beta)$ and some $(\beta m)$-sparse $\bm{\epsilon}$, the same algorithm with $D\le c_2 \log T/\log(1/\beta)$ returns arbitrarily large $\|\bx_T-\bx^\star\|_2$ with high probability. 
\end{theorem}

In general, the \emph{logarithmic} subsample size of \cite{cai2026subsample} is a substantial reduction of  the \emph{linear} subsample size  in  \cite{haddock2022quantile,steinerberger2023quantile,haddock2023subsampled}. Yet the downside of this result is that it only guarantees the linear convergence over the first $T$ iterations, and also, the subsample size is tied to the finite iteration horizon $T$ given beforehand. In practice, this  can be undesirable when $T$ is difficult to specify in advance, for example, when termination is governed by a complex stopping criterion or the run is extended adaptively to achieve higher accuracy.

Therefore, it is natural to ask whether a QRK algorithm can achieve \emph{the best of both worlds}, that is to use a logarithmic subsample size as in Theorem \ref{thm:logprevious} to achieve infinite-horizon linear convergence as in Theorems \ref{thm:fullprevious}--\ref{thm:linearprevious}. We provide the first affirmative answer in this paper.

\subsection{Main Contributions}
To get started, we make the observation that the original QRK algorithm with $D\le \beta m$ cannot achieve infinite-horizon linear convergence   due to the recurring projections onto corrupted rows. See Proposition \ref{prop:limitation}. As such, we have to modify the algorithm.

We propose a new variant of QRK in Algorithm \ref{alg:fixed}, which uses \emph{a fixed family of size-$D$ quantile subsets}  to compute the quantiles. The intuition is simple: if every subset contains sufficiently few corrupted rows (as formalised in Assumption \ref{assump:partition}), then its quantile can be well controlled at every iterate, thereby allowing us to control the potential effect of corrupted updates throughout the entire run.

How can we construct such a good family of size-$D$ quantile subsets? It is shown that, a uniform size-$D$ partition of $[m]:=\{1,2,\cdots,m\}$ provides these subsets,  
as long as $D$ is of order $\frac{\log m}{\log(1/\beta)}$. The following is a simplified version of our result.

\begin{theorem}[Simplified statement of our Theorem \ref{thm:end2end}] \label{thm:simplifiedupper}  Under normalized Gaussian matrix $\bA$ with $m\ge Cn$, $\beta\le c$, Algorithm \ref{alg:fixed}   using   $\underline{D\ge C_1\log m/\log(1/\beta)}$ and $\cI_j$'s constructed from a uniform size-$D$ partition of $[m]$ satisfies \[\|\bx_k-\bx^\star\|_2^2\le C_2(1-\frac{c_1}{n})^k\|\bx_0-\bx^\star\|_2^2,\qquad\forall k\ge 0\] with   probability at least $0.99-\frac{1}{n}$ (here, $0.99$ can be replaced by any $c_2<1$ up to change of $C_2$). 
\end{theorem}

\begin{figure}[ht!]
    \centering
    \setlength{\abovecaptionskip}{5pt}
    \includegraphics[width=0.70\linewidth]{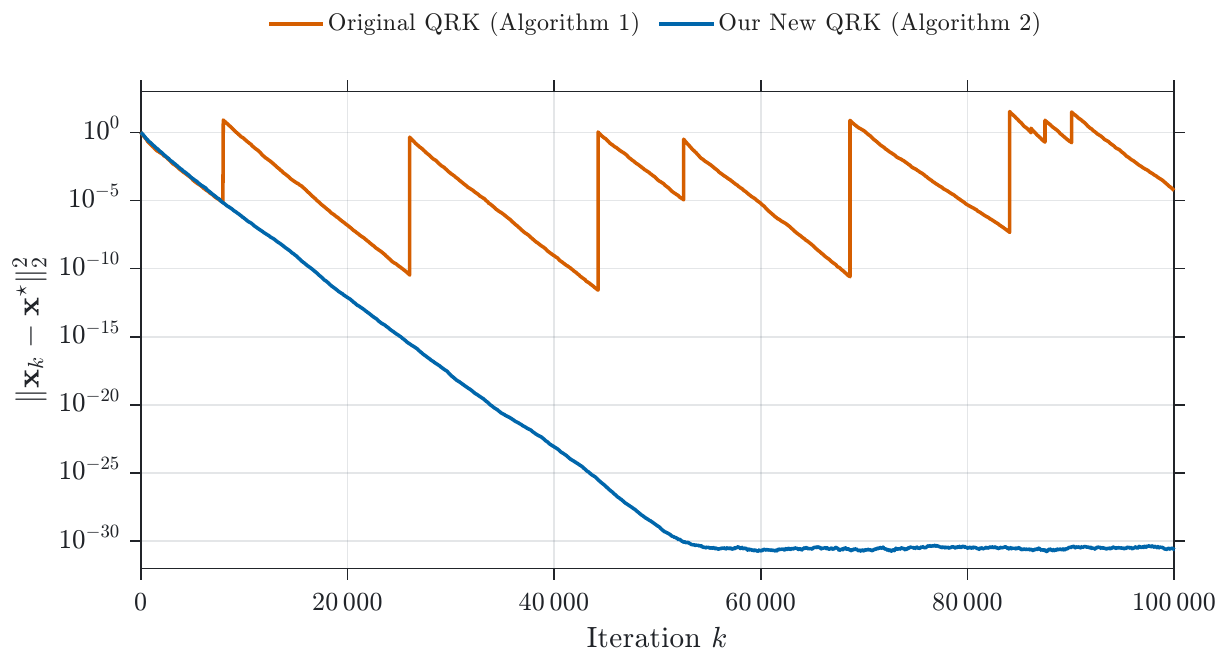}\par\nointerlineskip
    \caption{Squared error for the original QRK ($q=0.7$, sampling with replacement) and the proposed QRK ($q=0.7$, with $\{\cI_j\}_{j=1}^{100}$ from a uniform size-$10$ partition of $[1000]$) in solving the corrupted linear system~\eqref{corruptedls}.
    The rows of $\bA\in\R^{1000\times 120}$ and the vector $\bx^\star\in\R^{120}$ are drawn independently and uniformly from the unit sphere $\mathbb{S}^{119}$.
    The nonzero entries of $\bepsilon$ are drawn independently from $\mathrm{Unif}([-10,10])$.}
    \label{fig:qrk-intro}
\end{figure}

We pause to provide a numerical example to demonstrate the benefit of the proposed algorithmic change (i.e., using a fixed family of quantile subsets).
Specifically, we solve a $120$-dimensional linear system with $1{,}000$ measurements, $7\%$ of which are corrupted, using the original QRK (Algorithm~\ref{alg:original}) and our new QRK (Algorithm~\ref{alg:fixed}), both with a subsample size of $D=10$.
In the single run shown in Figure~\ref{fig:qrk-intro}, the original QRK exhibits recurring jumps in squared error over the first $10^5$ iterations, while our QRK converges linearly to an error plateau.

We also establish a converse result: for the proposed Algorithm \ref{alg:fixed} with a uniform size-$D$ partition, a subsample size of order $\frac{\log m}{\log(1/\beta)}$ is necessary for the infinite-horizon linear convergence. As such, one cannot substantially reduce the subsample size further without changing the algorithm.

\begin{theorem}[Simplified statement of our Theorem \ref{thm:lower1}] Under some $(\beta m)$-sparse $\bm{\epsilon}$,  Algorithm \ref{alg:fixed} using $D\le c \log m/\log(1/\beta)$ and $\cI_j$'s constructed from a uniform size-$D$ partition of $[m]$ does not converge to $\bx^\star$ with high probability.
\end{theorem}

Our techniques exhibit some important distinctions from the most relevant work \cite{cai2026subsample}. The main difference in the convergence analysis is that  we are able to control the moments of the quantiles through the goodness of the fixed quantile subsets, which is in general not possible in the original QRK algorithm. See more details in the discussion following Theorem \ref{thm:mainconvergence}. Also,  unlike the sampling with replacement analyzed \cite{cai2026subsample}, we analyze uniform partition and have to deal with the dependence among the indices used to compute the quantiles. Particularly, in the converse analysis, we bypass the difficulty by using the negative association property of multivariate hypergeometric distribution (cf. Lemma \ref{lem:negative}).

\subsection{Notation and Organization}\label{sec:organize} 
We write $T_1\lesssim T_2$ (or $T_1=O(T_2)$) if $T_1\le CT_2$ for some universal constant $C$, and write $T_1\gtrsim T_2$ if $T_1\ge cT_2$ for some universal constant $c>0$. We write $T_1\asymp T_2$  if $T_2\lesssim T_1\lesssim T_2$. For a nonempty finite multiset\,\footnote{An element may occur more than once in a multiset.} $\mathcal V=\{v_1,\ldots,v_N\}$ and $q\in(0,1)$, we define its $q$-quantile by
\(
    \mathsf Q_q(\mathcal V):=v_{(\lceil qN\rceil)},\)
where $v_{(1)}\le\cdots\le v_{(N)}$ are the values arranged in
nondecreasing order. For $\bv\in \R^n$, we use $\|\bv\|_2$, $\|\bv\|_1$ to denote the $\ell_2$ norm and $\ell_1$ norm, respectively. For matrix $\bM\in \R^{m\times n}$ and some $\mathcal{S}\subset [m]$, $\bM_{\mathcal{S}}\in\R^{|\mathcal{S}|\times n}$ denotes the submatrix consisting of the rows of $\bM$ in $\mathcal{S}$, $\|\bM\|_{\op}$ denotes the operator norm, and $\sigma_{\min}(\bM):= \inf_{\bu\in \mathbb{S}^{n-1}}\|\bM\bu\|_2$.  We denote the uniform distribution over $[d]:=\{1,2,\cdots,d\}$ by ${\rm Unif}([d])$. More notation will be introduced as needed.

The remainder of this paper is organized as follows. In Section \ref{sec:alg}, we show that the original QRK algorithm cannot converge linearly over infinite horizon with logarithmic subsample size and formally propose our new QRK algorithm. Section \ref{sec:main} establishes the infinite-horizon linear convergence of the proposed algorithm under  $D=O\Big(\frac{\log m}{\log(1/\beta)}\Big)$.  In Section \ref{sec:optimal}, we prove a converse result to indicate the optimality of the subsample size, up to a leading constant. We then report experimental results to corroborate our theoretical findings in Section \ref{sec:exp}. We close the paper with concluding remarks in Section \ref{sec:conclusion}.

\section{QRK Using A Fixed Family of Quantile Subsets} \label{sec:alg}
Throughout, we assume that $\beta m$ is a positive integer and write $\cC:=\supp(\bepsilon)=\{i\in[m]:\epsilon_i\ne 0\}$.
\begin{assumption}\label{assump:model}
    For some unknown true parameter $\bx^\star\in \R^n$ and a known measurement matrix $\bA=[\ba_1,\ba_2,\cdots,\ba_m]^\top\in \R^{m\times n}$, we observe $\bb = \bA\bx^\star + \bepsilon$ where $\bepsilon \in \R^m$ is a fixed, arbitrary $(\beta m)$-sparse vector.   
\end{assumption}


We shall pause to introduce \emph{filtration}. A filtration $(\cF_k)_{k\ge 0}$ is an increasing sequence of $\sigma$-algebras (i.e., $\cF_k\subset \cF_{k+1}$), where $\cF_k$ denotes  the information available at time $k$. We will repeatedly invoke the following lemma to establish the failure of QRK algorithms in this paper. 
 
\begin{lemma}\label{borel-cantelli}
Consider a sequence of events $\{E_k\}_{k\ge 0}$ where $E_k\in \cF_{k+1}$ for a  filtration $(\cF_k)_{k\ge 0}$. Suppose that there is a constant $P_0>0$ such that $\PP(E_k\mid \cF_k)\ge P_0$ holds for every $k\ge 0$. Then almost surely, $E_k$ occurs with infinitely many $k$'s.    
\end{lemma}
\begin{proof}
    This is a special instance of the Borel-Cantelli lemma; see, e.g., \cite[Theorem 4.3.4]{durrett2019probability}. We omit the proof. 
\end{proof}

The following lemma gives a lower bound on the estimation error after accepting a corrupted row. The geometric intuition is rather clear: viewing a Kaczmarz update with a corrupted row as a projection of the iterate onto the associated corrupted hyperplane, then the lower bound is simply the minimal distance of $\bx^\star$ to these corrupted hyperplanes.

\begin{lemma}\label{lem:projrows}Under Assumption \ref{assump:model},
    suppose the  rows of $\bA$ (i.e., $\ba_i$'s, $i\in[m]$) have unit $\ell_2$ norms. If $i\in\cC$ and $\bx_{k+1} = \bx_k - r_i\ba_i$, then $\|\bx_{k+1}-\bx^\star\|_2\ge \min_{i\in\cC}|\epsilon_i|$. 
\end{lemma}
\begin{proof}
    Simple algebra, along with $b_{i}=\ba_{i}^\top \bx^\star + \epsilon_{i}$, yields  
    \(\bx_{k+1}-\bx^\star = (\bI_n-\ba_{i}\ba_{i}^\top)(\bx_k-\bx^\star) + \epsilon_{i}\ba_{i}.\)     
    Since the two terms are orthogonal, we have 
    \begin{align}
        \|\bx_{k+1}-\bx^\star\|_2 \ge \|\epsilon_{i}\ba_{i}\|_2 = |\epsilon_{i}| \ge \min_{i\in\cC}|\epsilon_i|,\nonumber
    \end{align}
    where the last inequality follows from $i\in \cC$.  
\end{proof}

The original QRK algorithm uses fresh uniformly drawn samples to compute the quantiles, as outlined in Algorithm~\ref{alg:original}.

\begin{algorithm}[ht!]
\caption{Quantile Randomized Kaczmarz \cite{haddock2022quantile,cai2026subsample}}
\label{alg:original}
\textbf{Input:} measurement matrix $\bA\in\R^{m\times n}$ (with normalized rows); corrupted observation $\bb\in\R^m$; initialization $\bx_0\in\R^n$; quantile parameter $q\in(0,1)$; subsample size $D$ 
\begin{algorithmic}[1]
    \For{$k=0,1,2,\ldots$}
     \State Draw $i_k\sim{\rm Unif}([m])$, independently of anything else;  
\If{sampling \emph{without replacement}}
    \State Draw a uniformly random size-$D$ subset
    $\{j_{k,1},\ldots,j_{k,D}\}\subset[m]$,
    independently of anything else;
\EndIf
\If{sampling \emph{with replacement}}
    \State Draw
    $j_{k,1},\ldots,j_{k,D}\stackrel{\rm iid}{\sim}{\rm Unif}([m])$,
    independently of anything else;
\EndIf
        \State Compute the residual \(r_{i_k}:=\ba_{i_k}^\top \bx_k-b_{i_k}\) and quantile (the following set may be a multiset)
        \[\tau_{k}:=\mathsf{Q}_q\bigl(\{|\ba_{j_{k,1}}^\top \bx_k-b_{j_{k,1}}|,|\ba_{j_{k,2}}^\top \bx_k-b_{j_{k,2}}|,\cdots,|\ba_{j_{k,D}}^\top \bx_k-b_{j_{k,D}}|\}\bigr).\] 
        \State Update only when $|r_{i_k}|\le\tau_{k}$:
        \[
            \bx_{k+1}
            =\bx_k-r_{i_k} \ba_{i_k}\mathbbm{1}\{|r_{i_k}|\le\tau_{k}\}.
        \]
    \EndFor
\end{algorithmic}
\textbf{Output:} $\{\bx_k\}_{k\ge0}$
\end{algorithm}

When $D\le\beta m$, the original QRK algorithm cannot achieve infinite-horizon linear convergence, regardless of whether the rows are sampled with or without replacement. We formalise this fact in the following Proposition.

\begin{proposition} \label{prop:limitation}
    Under  Assumption \ref{assump:model}, suppose that the rows of $\bA$ have unit $\ell_2$ norm, and $|\cC|=\beta m$. Let $\{\bx_k\}_{k\ge 0}$ be obtained from either of the following algorithms with any $\bx_0$ and some $q\in (0,1)$:
    \begin{itemize}
        \item Algorithm \ref{alg:original} that uniformly samples $j_{k,1},j_{k,2},\cdots,j_{k,D}$ from $[m]$ without replacement, using $1\le D\le \beta m$; 
        \item Algorithm \ref{alg:original} that uniformly samples $j_{k,1},j_{k,2},\cdots,j_{k,D}$ from $[m]$ with replacement, using any $1\le D<\infty$. 
    \end{itemize}
    Then almost surely,
    \[
        \limsup_{k}\|\bx_k-\bx^\star\|_2 \ge \min_{i\in\cC}|\epsilon_i|.
    \]
\end{proposition}
\begin{proof}
Let $S_k=\{j_{k,1},\ldots,j_{k,D}\}$ denote the quantile subsample,
possibly a multiset, and let $\cF_k=\sigma(i_t,S_t:0\le t<k)$ which is the $\sigma$-algebra generated by $(i_t,S_t)_{t<k}$.
Then $\bx_k$ is $\cF_k$-measurable and the event
\(
    E_k:=\{i_k\in\cC,\ |r_{i_k}|\le\tau_k\}\)
belongs to $\cF_{k+1}$. In light of Lemma~\ref{lem:projrows}, $E_k$ implies $\|\bx_{k+1}-\bx^\star\|_2\ge \min_{i\in\cC}|\epsilon_i|$. 
Combining with Lemma~\ref{borel-cantelli}, it suffices to lower bound
$\PP(E_k\mid\cF_k)$ by a positive constant independent of $k$.

For sampling without replacement, note that
on the event $S_k\subseteq\cC$, at least $\lceil qD\rceil$
distinct indices $i\in S_k$ satisfy
$|\ba_i^\top\bx_k-b_i|\le\tau_k$, and all of them are corrupted.
Since $i_k$ is uniform on $[m]$ and independent of $S_k$ and
$\cF_k$, for $D\le\beta m$ we have
\[
    \PP(E_k\mid\cF_k)
    \ge \PP(S_k\subseteq\cC\mid\cF_k)\frac{\lceil qD\rceil}{m}
    =\frac{\binom{\beta m}{D}}{\binom{m}{D}}
      \frac{\lceil qD\rceil}{m}>0.
\]

For sampling with replacement, fix any $i_*\in\cC$.
If $i_k=j_{k,1}=\cdots=j_{k,D}=i_*$, then $|r_{i_k}|=\tau_k$,
so $E_k$ occurs. Hence, for any finite $D\ge 1$,
\[
    \PP(E_k\mid\cF_k)\ge m^{-(D+1)}>0.
\] 
This completes the proof.
\end{proof}

Therefore, one has to modify the algorithm to achieve infinite-horizon linear convergence under $D\le\beta m$. The main obstruction is that drawing \emph{fresh} quantile samples in each iteration almost surely leads to infinitely many projections onto corrupted rows, however rare such projections may be. 
As such, our major idea is to use a fixed family of   quantile subsets instead. More specifically, we shall fix $B$ quantile   subsets, $\{\cI_j\}_{j=1}^B$, from the beginning, and then (randomly) reuse these quantile subsets to compute the quantiles throughout the entire algorithm. Our hope is that all the fixed $\cI_j$'s are good enough to control the effect of potential projections onto corrupted rows.

Algorithm~\ref{alg:fixed} outlines our QRK variant. Compared to the original QRK, our QRK needs to additionally store $\{\cI_j\}_{j=1}^B$ using $BD$ row indices, while such cost is negligible in general.

\begin{algorithm}[ht!]
\caption{Quantile Randomized Kaczmarz Using a  Fixed Family of   Quantile Subsets}
\label{alg:fixed}
\textbf{Input:} measurement matrix $\bA\in\R^{m\times n}$ (with normalized rows); corrupted observation $\bb\in\R^m$; initialization $\bx_0\in\R^n$; quantile parameter $q\in(0,1)$; subsample size $D$; $B$ fixed size-$D$ quantile subsets $\{\cI_j\}_{j=1}^B$ (here, $|\cI_j|=D$ and $\cI_j\subset[m]$)
\begin{algorithmic}[1]
    \For{$k=0,1,2,\ldots$}
     \State Draw $i_k\sim{\rm Unif}([m])$, independently of anything else; 
        \State Draw $j_k\sim{\rm Unif}([B])$, independently of anything else;
        \State Compute the residuals and quantile: 
        \[r_{i_k}:=\ba_{i_k}^\top \bx_k-b_{i_k},\qquad \tau_{j_k}:=\mathsf{Q}_q\bigl(\{|\ba_i^\top \bx_k-b_i|:i\in \cI_{j_k}\}\bigr).\]
        \State Update only when $|r_{i_k}|\le\tau_{j_k}$:
        \[
            \bx_{k+1}
            =\bx_k-r_{i_k} \ba_{i_k}\mathbbm{1}\{|r_{i_k}|\le\tau_{j_k}\}.
        \]
    \EndFor
\end{algorithmic}
\textbf{Output:} $\{\bx_k\}_{k\ge0}$
\end{algorithm}

\begin{remark}
  The idea of reusing a fixed family of row subsets appeared in randomized
block Kaczmarz methods \cite{needell2014paved}, which repeatedly select a block from a fixed partition for performing the projection. For quantile RK, a recent work \cite{shvaiko2026quantile} proposed to draw a quantile from a whitelist maintained throughout the iterations. Despite some similarity, these algorithmic designs serve fundamentally different purposes.
\end{remark}

 
\section{Infinite-Horizon Linear Convergence} \label{sec:main}
The main aim of this section is to establish the infinite-horizon linear convergence of the proposed Algorithm \ref{alg:fixed} under some deterministic conditions. In the following we first formulate the assumption on the measurement matrix $\bA$. 

\begin{assumption}\label{assump:spectral}
   For the   parameter $q\in (0,1)$ in Algorithm \ref{alg:fixed}, the matrix $\bA$ has normalized rows (i.e., $\|\ba_j\|_2=1,\,\forall j\in[m]$) and satisfies the following for some $L,\kappa>0$:  
   \begin{align}\label{upperspectral}
       \sqrt{\frac{n}{m}}\|\bA\|_{\op}\le L,\qquad \min_{\substack{\mathcal{S}\subset[m]\\|\mathcal{S}|\ge qm/2}}\sqrt{\frac{n}{m}}\sigma_{\min}(\bA_\mathcal{S})\ge \kappa.
   \end{align}
\end{assumption}
\begin{remark}\label{rem:gaussian}
     Note that these conditions are also used in previous works \cite{haddock2022quantile,steinerberger2023quantile,cai2026subsample} and are satisfied by some canonical random matrices with high probability. Specifically, for normalized Gaussian matrix $\bA$ with i.i.d. ${\rm Unif}(\mathbb{S}^{n-1})$ rows, (\ref{upperspectral}) holds for some absolute constant $L$ and $\kappa \asymp q^{3/2}$
     with high probability, as long as $m\gtrsim_qn$.\,\footnote{We write $\gtrsim_q$, $\lesssim_q$ to allow the hidden constants to depend on $q$.} See  \cite[Lemma 3.7 \& Proposition 3.4]{haddock2022quantile} and \cite[Lemma 2.7]{cai2026subsample}. 
\end{remark}

Next, we enforce the assumption on the set of fixed quantile subsets, which requires that the fraction of corrupted rows in each subsample is bounded by $\frac{1-q}{2}$. Note that this immediately avoids the failure event $j_{k,1},j_{k,2},\cdots,j_{k,D}\in\cC$ leveraged in Proposition \ref{prop:limitation}. 

\begin{assumption}\label{assump:partition}
    $\cI_1,\cI_2,\cdots,\cI_B$ are disjoint (i.e., $\cI_{j_1}\cap \cI_{j_2}=\varnothing$ for $j_1\ne j_2$), of size $D$ and satisfy 
    \begin{align}
        |\cC\cap \cI_j|\le \frac{1-q}{2}D,\qquad \forall j\in [B]. \label{smalloverlap}
    \end{align}
\end{assumption}

We are in a position to establish our first main result: under the above assumptions, Algorithm \ref{alg:fixed} achieves infinite-horizon linear convergence in expectation. For simplicity, we assume $m=BD$ so that (under Assumption \ref{assump:partition}) $\{\cI_j\}_{j=1}^B$ forms a partition of $[m].$ Yet it should be noted that our result readily applies to a subsystem with $BD$ rows under simple adaptations.

\begin{theorem}[In-expectation linear convergence] \label{thm:mainconvergence}
    Assume   $m=BD$ and fix $(\bA,\bb,\bx_0,\{\cI_j\}_{j=1}^B)$ in Algorithm~\ref{alg:fixed}.  Under Assumptions \ref{assump:model}, \ref{assump:spectral} and \ref{assump:partition}, if $\beta$ is small enough such that 
    \begin{align}\label{positivegamma}
        \gamma:=\bigg(\frac{1}{2}-\frac{\beta}{q}\bigg)\kappa^2-L^2 \bigg(\frac{2\beta}{1-q}+2\sqrt{\frac{2\beta}{1-q}}\bigg)>0,
    \end{align}
    then the iterates $\{\bx_t\}_{t\ge 0}$ of Algorithm \ref{alg:fixed} satisfy 
    \begin{align} \label{infiniteconverge}
        \E\|\bx_t-\bx^\star\|_2^2 \le \Big(1-\frac{\gamma}{n}\Big)^t\|\bx_0-\bx^\star\|_2^2,\qquad \forall t\ge 0,
    \end{align}
    where the expectation is taken with respect to the randomness in Algorithm \ref{alg:fixed} before obtaining $\bx_t$.  
\end{theorem}

  Before giving the complete proof, we pause to sketch some proof techniques for Theorem  \ref{thm:mainconvergence} and compare with existing  analyses. We shall focus on the comparison with \cite{cai2026subsample} which also works with a logarithmically small $D$ and encounters similar challenges.

Observing that it is enough to establish the one-step contraction bound in (\ref{onestep}), our overall proof mechanism is to separately discuss the cases of $i_k\notin \cC$  and $i_k\in \cC$. By some technicalities analogous to previous works (cf. (\ref{cleanik})--(\ref{noisyik})) and taking expectations over our $i_k,j_k$ (cf. (\ref{expect1})--(\ref{defineT1T2})), we arrive at (\ref{defineT1T2}) where we let the \emph{ideal residual} be $z_i:=\ba_i^\top(\bx_k-\bx^\star)$, and  \[T_1:=\frac{1}{m}\sum_{i\notin\cC}z_i^2\PP_{j_k}(\tau_{j_k}\ge |z_i|)\] captures the contraction from accepting some $i_k\notin \cC$, whereas \[T_2:=\beta \E_{j_k}\tau^2_{j_k}+\frac{2\E_{j_k}\tau_{j_k}}{m}\sum_{i\in\cC}|z_i|\] 
controls the impact of accepting some $i_k\in\cC$. It remains to lower bound $T_1$ and upper bound $T_2$.

In $T_1$, it is difficulty to analyze $\PP_{j_k}(\tau_{j_k}\ge |z_i|)$ directly. Our idea is to restrict the summation to the $i\notin \cC$ with $z_i$ below some threshold $\tilde{s}$, which leads to $\PP_{j_k}(\tau_{j_k}\ge |z_i|)\ge \PP(\tau_{j_k}\ge\tilde{s})$ and therefore decouples $i$ and $j_k$. Under larger $\tilde{s}$, $\{i\notin\cC:|z_i|\le\tilde{s}\}$ is a larger set---meaning that we have more summands---while $\PP(\tau_{j_k}\ge\tilde{s})$ becomes smaller.  It turns out that we can set $\tilde{s}$   as in (\ref{settildes}) to achieve a good balance:
\begin{enumerate}
    \item[(a)] $|\{i\notin\cC:|z_i|\le\tilde{s}\}|\ge \frac{qm}{2}$, which allows for a lower bound on $\sum_{i\notin\cC:|z_i|\le\tilde{s}}z_i^2$ when combined the second condition of (\ref{upperspectral});
    \item[(b)] a constant fraction of $j\in[B]$ satisfy $\tau_{j_k}\ge\tilde{s}$, so that $\PP(\tau_{j_k}\ge\tilde{s}) $ is lower bounded by a constant (depending on $q,\beta$).
\end{enumerate}  
Here, we simply note that a similar idea has been used in the proof of Theorem 3.1 of \cite{cai2026subsample} (see Case II therein). Moreover, (a)   essentially enables an application of the classic Strohmer--Vershynin bound \cite{strohmer2009randomized} to the noiseless linear system consisting of the rows in $\{i\notin\cC:|z_i|\le\tilde{s}\}$, which is also an important ingredient in previous analyses \cite{haddock2022quantile,cai2026subsample}.

The main difference from existing analyses arises in controlling $T_2$, where we only need to control $\E_{j_k}\tau_{j_k}$, $\E_{j_k}\tau_{j_k}^2$ and $\sum_{i\in\cC}|z_i|$. We notice that it is not possible to control the moments of the quantile in the original QRK (Algorithm \ref{alg:original}): as in the proof of Proposition \ref{prop:limitation},  whenever $D\le\beta m$, in the update of $\bx_k$ all the quantile subsamples $j_{k,1},\cdots,j_{k,D}$ are corrupted with some strictly positive probability $P_0>0$; therefore,
\[\E\tau_k \ge P_0\min_{i\in \cC}|\ba_i^\top \bx_k-b_i|\ge P_0\min_{i\in\cC}\big(|\epsilon_i|-|\ba_i^\top(\bx_k-\bx^\star)|\big)\ge P_0\Big[\min_{i\in\cC}|\epsilon_i|-\|\bx_k-\bx^\star\|_2\Big],\]
which can be arbitrarily large.
In stark contrast, under a fixed family of quantile subsets satisfying Assumption \ref{assump:partition}, we are able to deterministically control $\tau_j$ (the quantile computed from the $\cI_j$) by the ideal residual; see (\ref{detertauj}). The quantile moments are then controlled by further averaging $B$ quantile subsets and using operator norm bound of $\bA$ in (\ref{upperspectral}).

\begin{proof}[Proof of Theorem \ref{thm:mainconvergence}]
We  first observe that it is sufficient to establish the following one-step contraction in expectation: conditioning on $\bx_k$, 
\begin{align}\label{onestep}
    \E_{i_k,j_k}\|\bx_{k+1}-\bx^\star\|_2^2 \le \Big(1-\frac{\gamma}{n}\Big)\|\bx_k-\bx^\star\|_2^2,
\end{align}
where \( \E_{i_k,j_k}\)  denotes the expectation taken over $(i_k,j_k)$. Indeed, iterating (\ref{onestep}) immediately yields (\ref{infiniteconverge}).

As such, we will focus on establishing (\ref{onestep}) for a given $\bx_k$. We use the conventions
\begin{align} \label{defineritauj}
   r_i = \ba_i^\top \bx_k -b_i~(i\in [m]),\qquad \tau_j =\sfQ_q\big(\{|\ba_i^\top \bx_k-b_i|:i\in\cI_{j}\}\big)~(j\in[B]), 
\end{align}
which are consistent with Algorithm \ref{alg:fixed}. Furthermore, we introduce the ideal residual that we may not have access at runtime:  
\begin{align}
    z_i = \ba_i^\top \bx_k - \ba_i^\top \bx^\star,\qquad i\in [m].\nonumber 
\end{align}
In view of $r_i= \ba_i^\top \bx_k - (\ba_i^\top \bx^\star +\epsilon_i) =  z_i-\epsilon_i$ for $i\in[m]$, we have
\begin{align}\label{ziriequal}
    z_i=r_i,\qquad \forall i\notin \cC.
\end{align}
By the update rule and $\|\ba_i\|_2=1$, simple algebra yields
\begin{align}
    &\|\bx_{k+1} -\bx^\star\|_2^2 = \|\bx_k-\bx^\star-r_{i_k}\ba_{i_k}\mathbbm{1}\{|r_{i_k}|\le \tau_{j_k}\}\|_2^2\nonumber\\
    &= \|\bx_k-\bx^\star\|_2^2 + [r_{i_k}^2 -2r_{i_k}\ba_{i_k}^\top(\bx_k-\bx^\star)]\mathbbm{1}\{|r_{i_k}|\le \tau_{j_k}\}\nonumber\\
    &= \|\bx_k-\bx^\star\|_2^2 + [r_{i_k}^2 -2r_{i_k}z_{i_k}]\mathbbm{1}\{|r_{i_k}|\le \tau_{j_k}\}. \label{cfhhere}
\end{align}
Furthermore, if $i_k \notin \cC$, then (\ref{ziriequal}) gives \begin{align}
     [r_{i_k}^2 -2r_{i_k}z_{i_k}]\mathbbm{1}\{|r_{i_k}|\le \tau_{j_k}\}= -z_{i_k}^2\mathbbm{1}\{|z_{i_k}|\le \tau_{j_k}\};\label{cleanik}
\end{align} if $i_k\in\cC$, then we  also  have the bound
\begin{align}
    |r_{i_k}^2 -2r_{i_k}z_{i_k}|\mathbbm{1}\{|r_{i_k}|\le \tau_{j_k}\}\le \tau_{j_k}^2 + 2\tau_{j_k}|z_{i_k}| .\label{noisyik}
\end{align} Therefore, 
continuing from (\ref{cfhhere}), we reach
\begin{align}
    \|\bx_{k+1} -\bx^\star\|_2^2 &\le \|\bx_k-\bx^\star\|_2^2  - z_{i_k}^2\mathbbm{1}\{|z_{i_k}|\le \tau_{j_k}\}\mathbbm{1}\{i_k\notin \cC\}+ (\tau_{j_k}^2 + 2\tau_{j_k}|z_{i_k}|)\mathbbm{1}\{i_k\in\cC\}.\nonumber 
\end{align}
Taking expectation over $i_k\sim {\rm Unif}([m])$ yields
\begin{align}
    \E_{i_k} \|\bx_{k+1} -\bx^\star\|_2^2 \le \|\bx_k-\bx^\star\|_2^2 - \frac{1}{m}\sum_{i\notin\cC}z_i^2\mathbbm{1}\{|z_i|\le \tau_{j_k}\} + \frac{1}{m}\sum_{i\in\cC}\Big(\tau_{j_k}^2 + 2\tau_{j_k}|z_i|\Big).\label{expect1}
\end{align}
Further taking expectation over $j_k\sim {\rm Unif}([B])$, along with $|\cC|\le \beta m$, delivers 
\begin{align} \label{defineT1T2}
    &\E_{i_k,j_k} \|\bx_{k+1} -\bx^\star\|_2^2 \le \|\bx_k-\bx^\star\|_2^2 - \underbrace{\frac{1}{m}\sum_{i\notin \cC}z_i^2 \PP_{j_k}(\tau_{j_k}\ge |z_i|)}_{:=T_1} +\underbrace{\beta \E_{j_k}\tau^2_{j_k}+\frac{2\E_{j_k}\tau_{j_k}}{m}\sum_{i\in\cC}|z_i|}_{:=T_2}.
\end{align}
It remains to   bound $T_1:= \frac{1}{m}\sum_{i\notin \cC}z_i^2 \PP_{j_k}(\tau_{j_k}\ge |z_i|)$ from below and control $T_2:=\beta \E_{j_k}\tau^2_{j_k}+\frac{2\E_{j_k}\tau_{j_k}}{m}\sum_{i\in\cC}|z_i|$. 

\paragraph{Bounding $T_1$.} Note that (\ref{positivegamma}) implies $\beta<\frac{q}{2}$. Since $q<1$, we have $1-\beta > 1-\frac{q}{2}>\frac{q}{2}$, and therefore $|[m]\setminus \cC| = m -|\cC| \ge (1-\beta)m > \frac{qm}{2}$. As such, we shall consider \begin{align}\label{settildes}
    \tilde{s}:= \sfQ_{\frac{qm}{2(m-|\cC|)}}\Big(\big\{|r_i|:i\notin\cC\big\}\Big)=\sfQ_{\frac{qm}{2(m-|\cC|)}}\Big(\big\{|z_i|:i\notin\cC\big\}\Big).
\end{align}
We then define two subsets of $[m]\setminus \cC$:
\begin{align}
    \cH:=\{i\notin\cC:|z_i|<\tilde{s}\},\qquad \cG: =\{i\notin\cC:|z_i|\le\tilde{s}\}.\nonumber 
\end{align}
By definition of $\tilde{s}$, we have
\begin{align}
    |\cH| \le \Big\lceil \frac{qm}{2}\Big\rceil -1 <\frac{qm}{2},\qquad |\cG|\ge \Big\lceil \frac{qm}{2}\Big\rceil \ge \frac{qm}{2}.\nonumber
\end{align}
We now restrict the range of $i$ in $T_1$ to $\cG$, yielding
\begin{align}\label{T1start}
    T_1 \ge \frac{1}{m}\PP_{j_k}\big(\tau_{j_k}\ge \tilde{s}\big)\sum_{i\in\cG} z_i^2 = \frac{|\{j\in[B]:\tau_j\ge \tilde{s}\}|}{mB}\sum_{i\in\cG} z_i^2.  
\end{align}
Next, we seek to lower bound $|\{j\in[B]:\tau_j\ge \tilde{s}\}|$ and $\sum_{i\in\cG} z_i^2$ separately. If $\tau_j<\tilde{s}$, then by the definition of $\tau_j$ in (\ref{defineritauj}), we have
\begin{align}
    \big|\{i\in \cI_j:|\ba_i^\top \bx_k-b_i|<\tilde{s}\}\big| \ge \lceil qD\rceil \ge qD.\nonumber
\end{align}
A summation over $\{j\in[B]:\tau_j<\tilde{s}\}$, together with the fact that $\cI_j$'s are disjoint, gives 
\begin{align}
    qD |\{j\in[B]:\tau_j<\tilde{s}\}| &\le \sum_{j:\tau_j<\tilde{s}} \big|\{i\in \cI_j:|\ba_i^\top \bx_k-b_i|<\tilde{s}\}\big|\nonumber
    \\
    &\le  \big|\{i\in [m]:|r_i|=|\ba_i^\top \bx_k-b_i|<\tilde{s}\}\big|.\nonumber
\end{align}
Since each row $i$ such that $|r_i|<\tilde{s}$ either belongs to $\cC$ or belongs to $\cH$, we arrive at 
\[
        qD |\{j\in[B]:\tau_j<\tilde{s}\}| \le |\cC| +|\cH| \le \Big(\beta+\frac{q}{2}\Big)m,
\]
which gives $|\{j\in[B]:\tau_j<\tilde{s}\}|\le (\beta+\frac{q}{2})\frac{m}{qD}=(\beta+\frac{q}{2})\frac{B}{q}$, and therefore 
\begin{align}\label{lower1}
   |\{j\in[B]:\tau_j\ge \tilde{s}\}| = B - |\{j\in[B]:\tau_j<\tilde{s}\}| \ge \Big(\frac{1}{2}-\frac{\beta}{q}\Big)B.
\end{align} 
Combining $z_i = \ba_i^\top(\bx_k-\bx^\star)$, $|\cG|\ge\frac{qm}{2}$ and (\ref{upperspectral}), we obtain 
\begin{align}\label{lower2}
    \sum_{i\in \cG}z_i^2 = \sum_{i\in \cG} [\ba_i^\top(\bx_k-\bx^\star)]^2\ge \min_{\substack{S\subset[m]\\|S|\ge qm/2}}\|\bA_S(\bx_k-\bx^\star)\|_2^2\ge \frac{m\kappa^2}{n}\|\bx_k-\bx^\star\|^2_2
\end{align}
Substituting (\ref{lower1}) and (\ref{lower2}) into (\ref{T1start}) yields
\begin{align}
    T_1 \ge \Big(\frac{1}{2}-\frac{\beta}{q}\Big)\frac{\kappa^2\|\bx_k-\bx^\star\|_2^2}{n}.\label{T1lower}
\end{align}

\paragraph{Bounding $T_2$.} To bound $T_2$, we only need to control $\E_{j_k}\tau^2_{j_k}$, $\E_{j_k}\tau_{j_k}$ and $\sum_{i\in\cC}|z_i|$. By Cauchy-Schwarz, $z_i= \ba_i^\top(\bx_k-\bx^\star)$ and (\ref{upperspectral}), we have
\begin{align}\label{sumzibound}
    \sum_{i\in\cC}|z_i|=\|\bA_{\cC}(\bx_k-\bx^\star)\|_1 \le \sqrt{\beta m}\|\bA_{\cC}(\bx_k-\bx^\star)\|_2 \le \sqrt{\frac{\beta}{n}}L m\|\bx_k-\bx^\star\|_2.
\end{align}
We now control $\E_{j_k}\tau^2_{j_k}$. For any $j\in[B]$, by definition of $\tau_j$ in (\ref{defineritauj}) and $|\cI_j|=D$, 
\begin{align}
    |\{i\in \cI_j:|r_i|\ge \tau_j\}| \ge D - \lceil qD\rceil + 1\ge (1-q)D.\nonumber
\end{align}
Combining with (\ref{smalloverlap}) and (\ref{ziriequal}), we obtain 
\begin{align}
    &|\{i\in \cI_j \setminus \cC:|z_i|\ge\tau_j\}| = |\{i\in \cI_j \setminus \cC:|r_i|\ge\tau_j\}|\nonumber \\
    &\ge  |\{i\in \cI_j :|r_i|\ge\tau_j\}| - |\cC\cap \cI_j| \ge \frac{(1-q)D}{2},\nonumber
\end{align}
which then delivers
\begin{align}\label{detertauj}
    \sum_{i\in\cI_j\setminus \cC}z_i^2\ge \frac{(1-q)D\tau_j^2}{2}\iff \tau_j^2 \le \frac{2}{(1-q)D}\sum_{i\in\cI_j\setminus \cC}z_i^2,\qquad \forall j\in[B]. 
\end{align}
Averaging over $j_k\sim {\rm Unif}([B])$ and using (\ref{upperspectral}), we obtain
\begin{align}
    \E_{j_k} \tau^2_{j_k} &\le \frac{2}{(1-q)BD}\sum_{j\in[B]} \sum_{i\in\cI_j\setminus\cC}z_i^2\nonumber \\
    &\le \frac{2}{(1-q)m} \|\bA(\bx_k-\bx^\star)\|_2^2 \le \frac{2L^2}{(1-q)n}\|\bx_k-\bx^\star\|_2^2. \label{secondmoment}
\end{align}
This also yields 
\begin{align}
    \label{firstmoment}
    \E_{j_k}\tau_{j_k} \le \sqrt{\E_{j_k}\tau_{j_k}^2} \le \sqrt{\frac{2}{(1-q)n}}L\|\bx_k-\bx^\star\|_2.
\end{align}
Combining (\ref{firstmoment}), (\ref{secondmoment}) and (\ref{sumzibound}) gives 
\begin{align}
    T_2\le \frac{2L^2}{n}\|\bx_k-\bx^\star\|_2^2 \bigg(\frac{\beta}{1-q}+\sqrt{\frac{2\beta}{1-q}}\bigg) \label{T2upper}
\end{align}
Substituting (\ref{T1lower}) and (\ref{T2upper}) into (\ref{defineT1T2}) yields the desired (\ref{onestep}). The proof is complete. 
\end{proof}

In the following, we   establish the in-probability convergence guarantee via the maximal inequality for nonnegative supermartingales. Note that similar techniques have appeared in previous analyses of randomized Kaczmarz (e.g., \cite{tan2019phase,kireeva2024randomized}). Before stating this technical tool, we shall briefly introduce some basic notions (see \cite{durrett2019probability} for a fuller account). Given a filtration $(\cF_k)_{k\ge 0}$, a sequence of random
variables $(M_k)_{k\ge 0}$ is said to be \emph{adapted} to
$(\cF_k)_{k\ge 0}$ if $M_k$ is $\cF_k$-measurable for every
$k\ge 0$. An adapted sequence $(M_k)_{k\ge 0}$ is said to be
a \emph{supermartingale} if $\E|M_k|<\infty$ for every $k\ge 0$
and
\begin{align}
    \E[M_{k+1}\mid \cF_k] \le M_k
    \quad \text{almost surely},\qquad \forall k\ge 0.\nonumber
\end{align}
A supermartingale is said to be \emph{nonnegative} if
$M_k\ge 0$ almost surely for every $k\ge 0$.

\begin{lemma}[Maximal inequality for nonnegative supermartingales; see, e.g., \cite{durrett2019probability}] \label{lem:maximal} If $(M_k)_{k\ge 0}$ is a nonnegative supermartingale, then we have
\[\PP\bigg(\sup_{k\ge 0}M_k >\lambda\bigg)\le \frac{\E M_0}{\lambda},\qquad \forall \lambda>0.\]
\end{lemma}

We are in a position to establish the high-probability convergence. 
\begin{theorem}[In-probability linear convergence] \label{thm:maininprob}In the setting of Theorem \ref{thm:mainconvergence},  for any $\delta\in(0,1)$, the iterates of Algorithm \ref{alg:fixed} satisfy 
\begin{align}
    \PP \bigg(\|\bx_k-\bx^\star\|_2^2\le \frac{1}{\delta}\Big(1-\frac{\gamma}{n}\Big)^k\|\bx_0-\bx^\star\|_2^2,\quad \forall k\ge 0\bigg)\ge 1-\delta,\nonumber 
\end{align}
where the probability is on the randomness of $(i_k,j_k)_{k=0}^\infty$. 
\end{theorem}
\begin{proof}
    With the data and the partition fixed, let
$\cF_k=\sigma(i_\ell,j_\ell:0\le\ell<k)$.
Then $\bx_k$ is $\cF_k$-measurable.
Since $(i_k,j_k)$ is independent of $\cF_k$,
(\ref{onestep}) gives 
    \begin{align}
        \E \bigg[\|\bx_{k+1}-\bx^\star\|_2^2\,\bigg|\,\cF_k\bigg] \le \Big(1-\frac{\gamma}{n}\Big)\|\bx_k-\bx^\star\|_2^2,\qquad \forall k\ge 0,\nonumber
    \end{align}
    which then gives 
      \begin{align}\label{super1}
        \E \bigg[\frac{\|\bx_{k+1}-\bx^\star\|_2^2}{(1-\frac{\gamma}{n})^{k+1}}\,\bigg|\,\cF_k\bigg] \le  \frac{\|\bx_k-\bx^\star\|_2^2}{(1-\frac{\gamma}{n})^{k}},\qquad \forall k\ge 0.
    \end{align}
    Therefore, we let $M_k:= \frac{\|\bx_k-\bx^\star\|_2^2}{(1-\frac{\gamma}{n})^{k}}$, then by (\ref{super1}), $(M_k)_{k\ge 0}$ is a nonnegative supermartingale. Without loss of generality, we assume $\bx_0\ne \bx^\star$. Applying Lemma \ref{lem:maximal} with $\lambda = \frac{1}{\delta}\|\bx_0-\bx^\star\|_2^2$, we obtain that 
    \begin{align}
        \PP\bigg(\sup_{k\ge 0}\frac{\|\bx_k-\bx^\star\|_2^2}{(1-\frac{\gamma}{n})^k}\le \frac{\|\bx_0-\bx^\star\|_2^2}{\delta} \bigg) \ge 1 - \delta.\nonumber
    \end{align}
    The claim follows immediately. 
\end{proof}

\subsection{Uniform Equal-Size Partition}

Theorem \ref{thm:mainconvergence} hinges on Assumptions \ref{assump:spectral} and \ref{assump:partition}, and it has been noted in Remark \ref{rem:gaussian} that Assumption \ref{assump:spectral} is satisfied by   normalized Gaussian matrices. The main aim of this section is to show that the quantile subsets obeying Assumption \ref{assump:partition} can be constructed via a uniform partition of $[m]$.

Specifically, we assume $m=BD$, then a uniform size-$D$ partition of $[m]$, denoted by $(\cI_1,\cdots,\cI_B)$, can be realized by drawing $\pi:[m]\to[m]$ as a uniform random permutation of $[m]$ and then setting $\cI_j:=\{\pi((j-1)D+1),\cdots,\pi(jD)\}$, $j\in[B]$.

It this section, we need to work with hypergeometric distribution and invoke its Chernoff bound.  
\begin{definition}[Hypergeometric distribution]
Given $N$ objects, $K$ of which are marked. If we uniformly draw $M$ objects from the $N$ objects without replacement (or equivalently, draw a uniform size-$M$ subset of the $N$ objects), then the number of marked objects in the $M$ objects follows the hypergeometric distribution ${\rm Hypergeom}(N,K,M)$.     
\end{definition} 
\begin{lemma}
    [Hypergeometric Chernoff bound; see, e.g., \cite{hoeffding1963probability}] \label{lem:hyperchernoff}If $X\sim {\rm Hypergeom}(N,K,M)$ for some $1\le M<N,~1\le K<N$, then for any $\frac{K}{N}<\alpha<1$, it holds that 
    \[\PP(X\ge \alpha M)\le \exp\bigg(-M\cdot \KL\Big(\alpha\Big\|\frac{K}{N}\Big)\bigg),\]
    where $\KL(p\|q):=p\log (\frac{p}{q})+(1-p)\log(\frac{1-p}{1-q})$ for $p,q\in(0,1)$. 
\end{lemma}

The following result shows that, as long as $D$ is suitably large, a uniform partition of $[m]$ in size-$D$ subsets yields  $(\cI_i)_{i\in[B]}$ satisfying Assumption \ref{assump:partition} with high probability.

\begin{theorem}[Uniform partition respects Assumption \ref{assump:partition}] \label{thm:partition}
    Assume $m=BD$, and fix $\cC\subset [m]$ such that $|\cC|\le \beta m$ for some $0<\beta <\frac{1-q}{2}$. Let $(\cI_1,\cdots,\cI_B)$ be a uniform random partition of $[m]$ into $B$ size-$D$ disjoint subsets. Then, given any $\delta\in(0,1)$, if 
    \begin{align}\label{size1}
        D \ge \frac{\log(B/\delta)}{\KL(\frac{1-q}{2}\|\beta)},
    \end{align}
    then Assumption \ref{assump:partition} holds with probability at least $1-\delta$. More specifically, assume additionally that $2\le n\le m$ and $\beta\le 2^{-\frac{4}{1-q}}$, then   Assumption \ref{assump:partition} holds with probability at least $1-\frac{1}{n}$ as long as 
    \begin{align}\label{size2}
        D \ge \frac{8}{1-q}\frac{\log m}{\log(1/\beta)}. 
    \end{align}
\end{theorem}
\begin{proof}
    If $\cC=\varnothing$ or $D=m$, the conclusion is trivial. Therefore we consider $\cC\ne \varnothing$. In this case, since each $\cI_j$ is a uniform size-$D$ subset of $[m]$, we have
    \begin{align}
        |\cC\cap \cI_j| \sim {\rm Hypergeom}(m,|\cC|,D),\qquad \forall j\in[B].\nonumber 
    \end{align}
    Therefore, by Lemma \ref{lem:hyperchernoff} and $\frac{|\cC|}{m}\le \beta < \frac{1-q}{2}$,
    \begin{align}
        \PP\bigg(|\cC\cap \cI_j|>\frac{1-q}{2}D\bigg) &\le \exp \bigg(-D\cdot\KL\Big(\frac{1-q}{2}\Big\|\frac{|\cC|}{m}\Big)\bigg)\nonumber\\&\le \exp \bigg(-D\cdot\KL\Big(\frac{1-q}{2}\Big\|\beta\Big)\bigg),\qquad \forall j\in[B].\nonumber 
    \end{align}
    Taking a union bound, we obtain that Assumption \ref{assump:partition} holds with probability at least 
    \begin{align}
        1- B\exp \bigg(-D\cdot\KL\Big(\frac{1-q}{2}\Big\|\beta\Big)\bigg),\nonumber 
    \end{align}
    which is at least $1-\delta$ under (\ref{size1}). It remains to show that (\ref{size2}) suffices to ensure a success probability at least $1-\frac{1}{n}$. Setting $\delta=\frac{1}{n}$, then $\log(B/\delta) =\log(nB)\le 2\log m$ (since $B,\,n\le m$), and therefore a sufficient condition for (\ref{size1}) is given by 
    \begin{align}
        D \ge \frac{2\log m}{\KL(\frac{1-q}{2}\|\beta)}. \label{size20}
    \end{align} Moreover, 
    \begin{align}
        \KL\Big(\frac{1-q}{2}\Big\|\beta\Big) &= \frac{1-q}{2}\log\frac{(1-q)/2}{\beta} + \frac{1+q}{2}\log\frac{(1+q)/2}{1-\beta}\nonumber\\
        &\stackrel{(a)}{\ge} \frac{1-q}{2}\log\frac{1}{\beta} - \log 2 \stackrel{(b)}{\ge} \frac{1-q}{4}\log\frac{1}{\beta}, \label{inequ1}
    \end{align}
    where in $(a)$ we use $-a\log a-(1-a)\log(1-a)\le \log 2$, in $(b)$ we use $\log\frac{1}{\beta}\ge \frac{4\log 2}{1-q}$ that follows from $\beta\le 2^{-\frac{4}{1-q}}$. Substituting (\ref{inequ1}) into (\ref{size20}) yields (\ref{size2}). The proof is complete. 
\end{proof} 
\begin{remark}
    In our algorithm, one has to store a partition of $[m]$ beforehand, and Theorem \ref{thm:partition} shows that one can store a fixed uniform size-$D$ partition with $D\gtrsim _q\frac{\log m}{\log(1/\beta)}$. Here, we comment that one can simply use the ``consecutive'' partition $\tilde{\cI}_j:=\{(j-1)D+1,\cdots,jD\},\,j\in[B]$ under random corruption, thus further saving the storage of the partition. One prominent example is the  Massart noise models \cite{jeong2025stochastic,battaglia2026quantile} in which   each measurement is corrupted independently with $\beta$ probability (but once corrupted, can be changed to arbitrary values once). Under Massart noise, one can show that $\{\tilde{\cI}_j:j\in[B]\}$ with $D\gtrsim _q \frac{\log m}{\log(1/\beta)}$ satisfies Assumption \ref{assump:partition} with high probability, by using the Chernoff bound for binomial variable along with a union bound. 
\end{remark}

\subsection{End-to-End Guarantee}

In the following, we combine Theorems \ref{thm:maininprob} and \ref{thm:partition}  to obtain the end-to-end guarantee (for Algorithm \ref{alg:fixed} with a uniform size-$D$ partition $\cI_j$'s).
\begin{theorem}[Guarantee for Algorithm \ref{alg:fixed} with Uniform Partition] \label{thm:end2end}Assume $m=BD$, fix $(\bA,\bb,\bx_0)$ in Algorithm \ref{alg:fixed}, and draw $\{\cI_j\}_{j=1}^B$ in Algorithm \ref{alg:fixed} as a uniform size-$D$ partition of $[m]$. Assume that Assumptions \ref{assump:model} and \ref{assump:spectral} hold, and $\beta$ is small enough such that (\ref{positivegamma}) holds. For any $\delta_1,\delta_2\in (0,1)$, if 
\begin{align}
    D \ge \frac{\log(B/\delta_1)}{\KL(\frac{1-q}{2}\|\beta)},\label{size3}
\end{align}
then with probability at least $1-\delta_1-\delta_2$ (on the randomness of   $\{\cI_j\}_{j=1}^B$ and $(i_k,j_k)_{k\ge0}$), the iterates $(\bx_k)_{k=0}^\infty$ of Algorithm \ref{alg:fixed} satisfy
\begin{align}
    \|\bx_k-\bx^\star\|_2^2\le \frac{1}{\delta_2}\Big(1-\frac{\gamma}{n}\Big)^k\|\bx_0-\bx^\star\|_2^2,\qquad \forall k\ge 0.\nonumber
\end{align}
More specifically, under the further assumptions $2\le n\le m$ and $\beta\le 2^{-\frac{4}{1-q}}$, if $D \ge \frac{8}{1-q}\frac{\log m}{\log(1/\beta)}$ (as in (\ref{size2})) holds, then with probability at least $0.99-\frac{1}{n}$ we have 
\begin{align}
    \|\bx_k-\bx^\star\|_2^2\le 100\Big(1-\frac{\gamma}{n}\Big)^k\|\bx_0-\bx^\star\|_2^2,\qquad \forall k\ge 0.\nonumber
\end{align}
\end{theorem}
\begin{proof}
    By Theorem \ref{thm:partition}, under (\ref{size3}) we have that Assumption \ref{assump:partition} holds with probability at least $1-\delta_1$ (on the randomness of $\cI_j$'s). We then fix the randomly drawn $\cI_j$'s and  apply Theorem~\ref{thm:maininprob}, yielding that the claimed linear convergence holds with probability at least $1-\delta_2$ (on the randomness of $(i_k,j_k)_{k\ge 0}$). A union bound yields the claim with probability at least $1-\delta_1-\delta_2$. The more specific statement can be shown similarly by combining the guarantee of (\ref{size2}) in Theorem~\ref{thm:partition} and setting $\delta_2=\frac{1}{100}$. 
\end{proof}


Note that combining Theorem \ref{thm:end2end} and Remark \ref{rem:gaussian} gives the Theorem \ref{thm:simplifiedupper} claimed in the `Introduction.'

To put our result in perspective, we   point out that  the original QRK \cite{haddock2022quantile} and most of the follow-up variants \cite{cheng2023block,battaglia2025reverse,castillo2025quantile,battaglia2026quantile2} compute the quantiles using all the measurements in each iteration. As restated in Theorem \ref{thm:linearprevious}, the first convergence result for a subsampled QRK, due to \cite{haddock2023subsampled}, still requires a subsample size linear on $m$. To the our best knowledge, \cite{cai2026subsample} is the only prior work that establishes linear convergence for Algorithm \ref{alg:original} with a logarithmic subsample size $D=O\big(\frac{\log T}{\log(1/\beta)}\big)$ over the first $T$ iterations. The following remark shows that our $D=O\big(\frac{\log m}{\log(1/\beta)}\big)$ is in general comparable to that of \cite{cai2026subsample}. 

\begin{remark}    In view of \cite[Theorem 3.1]{cai2026subsample}, one needs $T\gtrsim n\log(\epsilon^{-1})$ to guarantee $\epsilon\|\bx_0-\bx^\star\|_2^2$ approximation error, and in this case their $O\Big(\frac{\log T}{\log(1/\beta)}\Big)$ translates into   $O\Big(\frac{\log n+\log\log(\epsilon^{-1})}{\log(1/\beta)}\Big)$.
   The above Theorem \ref{thm:end2end} shows that the proposed QRK Algorithm achieves infinite-horizon linear convergence---thus resolving the finite-horizon limitation of \cite{cai2026subsample}---under a logarithmic subsample size  $D=O\Big(\frac{\log m}{\log(1/\beta)}\Big)$ which is comparable to that of \cite{cai2026subsample} under a mild condition $m\le n^{100}$. 
\end{remark}

    There has been the nuance of sampling the quantile subsets with or without replacement in QRK; see, e.g., Algorithm \ref{alg:original}. For the proposed Algorithm \ref{alg:fixed}, while our theoretical analysis has focused on disjoint quantile subsets that form a partition of $[m]$ (which is akin to sampling without replacement in Algorithm \ref{alg:original}), our  numerical results in Figure \ref{fig:exp1} show similar convergence behavior for Algorithm \ref{alg:fixed} with independent multisets $\cI_j$'s with i.i.d. ${\rm Unif}([m])$ entries.

\section{Optimality of the Subsample Size} \label{sec:optimal}
In this section, we focus on Algorithm \ref{alg:fixed} with a uniform size-$D$ partition and complement Theorem \ref{thm:end2end} by the following
converse result: if $D\le c\frac{\log m}{\log(1/\beta)}$, then with high probability the iterates do not converge to $\bx^\star$. To this end, we start with the failure event of \emph{some quantile subset being fully corrupted}. 

\begin{lemma}[Failure event] \label{lem:failure}Consider the iterates $(\bx_k)_{k\ge 0}$ of Algorithm \ref{alg:fixed} with fixed $(\bA,\bb,\bx_0,\{\cI_j\}_{j=1}^B)$. Under Assumption \ref{assump:model}, assume  that the rows of $\bA$ have unit $\ell_2$ norms, and that $m=BD$ and $\cI_1,\cdots,\calI_B$ are mutually disjoint and of size $D$.   If  $\cI_{j_*}\subset \cC$ for some $j_*\in[B]$, then almost surely on the randomness of $(i_k,j_k)_{k\ge 0}$ in Algorithm \ref{alg:fixed}, we have
\begin{align} \label{failure1}
    \limsup_{k\ge 0}\|\bx_k-\bx^\star\|_2\ge \min_{i\in\cC}|\epsilon_i|. 
\end{align}
\end{lemma}
    Note that (\ref{failure1}) implies the failure of   convergence to $\bx^\star$ as $\min_{i\in\cC}|\epsilon_i|$ can be arbitrarily large in corrupted linear systems. 
\begin{proof}[Proof of Lemma \ref{lem:failure}]
With the data and the partition fixed, let
$\cF_k=\sigma(i_t,j_t:0\le t<k)$.
Conditioning on   $\cF_k$,
    we   study the update of $\bx_k$ to $\bx_{k+1}$ and show that $\|\bx_{k+1}-\bx^\star\|_2 \ge \min_{i\in\cC}|\epsilon_i|$ happens with positive probability on $(i_k,j_k)$. Indeed,   defining \[\cI_{*}:=\bigg\{i\in\cI_{j_*}:|\ba_i^\top \bx_k-b_i|\le \sfQ_q\Big(\big\{|\ba_i^\top \bx_k-b_i|:i\in \cI_{j_*}\big\}\Big) \bigg\},\]  
   which satisfies $|\cI_{*}|\ge \lceil qD\rceil\ge qD$ by definition of the quantile, then we have
    \begin{align}\label{P0lower1}
        \PP\bigg(\|\bx_{k+1}-\bx^\star\|_2 \ge \min_{i\in\cC}|\epsilon_i|\,\Big|\,\cF_k\bigg)\stackrel{(a)}{\ge} \PP\bigg(j_k = j_*,\,i_k\in \calI_*\,\Big|\,\cF_k\bigg) \stackrel{(b)}{=} \frac{1}{B}\cdot \frac{|\calI_*|}{m}\ge \frac{qD}{Bm}:= P_0>0,
    \end{align}
    where $(b)$ holds because $j_k\sim {\rm Unif}([B])$ and $i_k\sim {\rm Unif}([m])$ are independent. 
    We now explain $(a)$. In fact, if $j_k = j_*,\,i_k\in \calI_*$, then $\bx_{k+1}$  in Algorithm \ref{alg:fixed} is obtained from $\bx_k$ via \(\bx_{k+1} =  \bx_k - \big(\ba_{i_k}^\top \bx_k-b_{i_k}\big)\ba_{i_k}.\) Applying Lemma \ref{lem:projrows} yields $(a)$. In light of (\ref{P0lower1}), the desired claim follows from Lemma \ref{borel-cantelli}. 
\end{proof}

All that remains is to show that $\cI_{j_*}\subset\cC$ for some $j_*\in[B]$ occurs with high probability in a uniform size-$D$ partition with $D\le c\frac{\log m}{\log(1/\beta)}$. It turns out that we need to work with multivariate hypergeometric distribution that generalizes the hypergeometric distribution in Section \ref{sec:main}. For completeness, we provide a definition in the following. 

\begin{definition}[Multivariate
hypergeometric distribution] \label{def:multihyper}Consider a population of $N$ objects partitioned into $B$ categories
of sizes $K_1,\ldots,K_B$, where $\sum_{j=1}^B K_j=N$.
Select $M$ objects uniformly without replacement,
and let $X_j$ denote the number of selected objects in category $j$.
Then $(X_1,\ldots,X_B)$ is said to follow a multivariate
hypergeometric distribution. 
\end{definition}

The main technical lemma is concerned with
the negative association property of multivariate hypergeometric distribution. 

\begin{lemma}[Negative association of multivariate hypergeometric distribution \cite{joag1983negative}] \label{lem:negative} Assume that $(N_1,\cdots,N_K)$ has a multivariate hypergeometric distribution. Then for any thresholds $t_1,\cdots,t_K\in \R$, we have 
\(\PP \Big(N_j\le t_j,~\forall j\in [K]\Big) \le \prod_{j=1}^K \PP\big(N_j\le t_j\big).\)
\end{lemma}

We are now ready to establish the main result in this section.

\begin{theorem}[$D\gtrsim \frac{\log m}{\log (1/\beta)}$ is necessary for convergence] \label{thm:lower1}Assume $m=BD$, fix $(\bA,\bb,\bx_0)$ in Algorithm \ref{alg:fixed}, and draw $\{\cI_j\}_{j=1}^B$ in Algorithm \ref{alg:fixed} as a uniform size-$D$ partition of $[m]$. If the rows of $\bA$ have unit $\ell_2$ norms, $ 0<\beta<1$  and $|\cC|=\beta m$, $4\beta \log^2(\frac{1}{\beta})m\ge \log^2m$, and 
\begin{align}
    \label{size4}
    1\le D\le \frac{\log m}{2\log(1/\beta)}, 
\end{align}
then 
\begin{align}
    \PP\bigg(\limsup_{k\ge 0}\|\bx_k-\bx^\star\|_2\ge \min_{i\in\cC}|\epsilon_i|\bigg) \ge 1-\exp\Big(-\frac{\sqrt{m}}{2D}\Big).\nonumber 
\end{align}
\end{theorem}
\begin{proof}
    By Lemma \ref{lem:failure}, all we need to prove is the following: with probability at least $1-\exp(-\frac{\sqrt{m}}{2D})$ (on the uniform size-$D$ partition of $[m]$), $\cI_j\subset \cC$ for some $j\in [B]$. We write $N_j:=|\cC\cap \cI_j|$ for $j\in[B]$, then since $\cI_j\subset \cC$ if and only if $N_j=D$,  it remains to prove 
    \[\PP\bigg(\exists j\in[B]\textrm{ such that }N_j = D\bigg)\ge 1-\exp\Big(-\frac{\sqrt{m}}{2D}\Big).\]
    Since $N_j\in \{0,1,\cdots, D\}$, equivalently we seek to prove 
    \begin{align}\label{enoughh}
        \PP\bigg(\forall j\in[B],~~N_j\le D-1\bigg) \le \exp\Big(-\frac{\sqrt{m}}{2D}\Big).
    \end{align}
    In the remainder of this proof we establish (\ref{enoughh}).

    Since $(N_1,\cdots, N_B)$ follows a multivariate hypergeometric distribution,\,\footnote{To see this, we realize the uniform size-$D$ partition of $[m]$ by $\cI_j = \{\pi((j-1)D+1),\cdots,\pi(jD)\}$, where $\pi:[m]\to [m]$ is a uniform permutation of $[m]$; see the statement of Theorem \ref{thm:partition}. For the fixed size-$(\beta m)$ $\cC$, we have $N_j=|\cC\cap \cI_j|=|\pi^{-1}(\cC)\cap \{(j-1)D+1,\cdots,jD\}|$. Since $\pi^{-1}(\cC)$ is a uniform random size-$(\beta m)$ subset of $[m]$, comparing with Definition \ref{def:multihyper} finds that $(N_1,\cdots,N_B)$ follows a multivariate hypergeometric distribution.} Lemma \ref{lem:negative} gives 
    \begin{align} \label{negaproperty}
        \PP\bigg(\forall j\in[B],~~N_j\le D-1\bigg) \le \prod_{j=1}^B \PP\big(N_j \le D-1\big) :\stackrel{(a)}{=} (1-\tilde{P})^B,
    \end{align}
    where in $(a)$ we note that each $N_j$ (marginally) follows a hypergeometric distribution ${\rm Hypergeom}(m,\beta m,D)$ and then we let $\tilde{P}:= \PP(N_j=D)$ so that $1-\tilde{P}= \PP(N_j\le D-1)$.    We now seek a lower bound on $\tilde{P}$. Suppose $D\ge 2$, then 
    \begin{align}
        \tilde{P}&= \PP(N_j=D) = \frac{\binom{\beta m}{D}}{\binom{m}{D}} = \prod_{t=0}^{D-1}\frac{\beta m -t}{m-t}\nonumber\\
        &= \beta ^D \prod_{t=0}^{D-1}\frac{1-\frac{t}{\beta m}}{1-\frac{t}{m}} \stackrel{(a)}{\ge} \beta ^D \prod_{t=0}^{D-1}\Big(1-\frac{t}{\beta m}\Big)\nonumber \\&\stackrel{(b)}{\ge} \beta ^D\Big(1-\frac{D(D-1)}{2\beta m}\Big) \stackrel{(c)}{\ge}\frac{\beta ^D}{2},\label{lowertildeP}
    \end{align}
    where $(a)$ is due to $1-\frac{t}{m}\le 1$, $(b)$ follows from the inequality $\prod_t (1-u_t) \ge 1-\sum_t u_t$ for $u_t\in [0,1]$, and $(c)$ holds because $D(D-1)\le \frac{\log ^2m}{4\log^2(1/\beta)}\le \beta m$. If $D=1$, we also have $\tilde{P}=\beta\ge \frac{\beta ^D}{2}$. Note that $D\le \frac{\log m}{2\log(1/\beta)}$ gives $\beta ^D \ge \frac{1}{\sqrt{m}}$,  we substitute $\tilde{P}\ge \frac{\beta ^D}{2}$ into (\ref{negaproperty}) to obtain 
    \begin{align*}
        &\PP\bigg(\forall j\in[B],~~N_j\le D-1\bigg) \le \exp\Big(B\log(1-\tilde{P})\Big)\\&\le \exp\Big(-\frac{B\beta ^D}{2}\Big) \le \exp\Big(-\frac{m/D}{2\sqrt{m}}\Big)=\exp\Big(-\frac{\sqrt{m}}{2D}\Big).
    \end{align*}
    This yields (\ref{enoughh}) and completes the proof. 
\end{proof}
\begin{remark}
    It should be noted that Theorem \ref{thm:lower1} is   algorithm-specific, that is, specifically for Algorithm \ref{alg:fixed} with $\cI_j$'s constructed from a uniform partition of $[m]$. As such, it remains unclear whether  a different QRK variant may be capable of achieving infinite-horizon linear convergence with subsample size $D\ll \frac{\log m}{\log(1/\beta)}$.
\end{remark}
\section{Experimental Results}\label{sec:exp}
The experiments presented in this section were conducted using MATLAB R2026b on a  MacBook Pro featuring an Apple M5 Pro chip and 24~GB of unified memory. In the first two experiments with synthetic data in Sections \ref{sec:exp1}--\ref{sec:exp2}, we  generate  $\bA\in\R^{m\times n}$ with i.i.d.   ${\rm Unif}(\mathbb{S}^{n-1})$ rows. The ground truth $\bx^\star\in\R^n$ is also drawn uniformly from $\mathbb{S}^{n-1}$, while the initial iterate   is set to $\bx_0=\bm{0}$. For a given corruption level $\beta$, the corruption vector $\boldsymbol{\epsilon}$ has exactly $\beta m$ nonzero entries. We additionally provide a real data application to X-ray tomography in Section \ref{sec:exp3}. The Matlab codes for reproducing our results are available in a GitHub repository.\,\footnote{\texttt{https://github.com/junrenchen58/Fixed-Partition-QRK}}

 \subsection{Benefits of Using Fixed and Small Quantile Subsets} \label{sec:exp1}
\begin{figure}[ht!]
    \centering
    \includegraphics[width=0.85\linewidth]{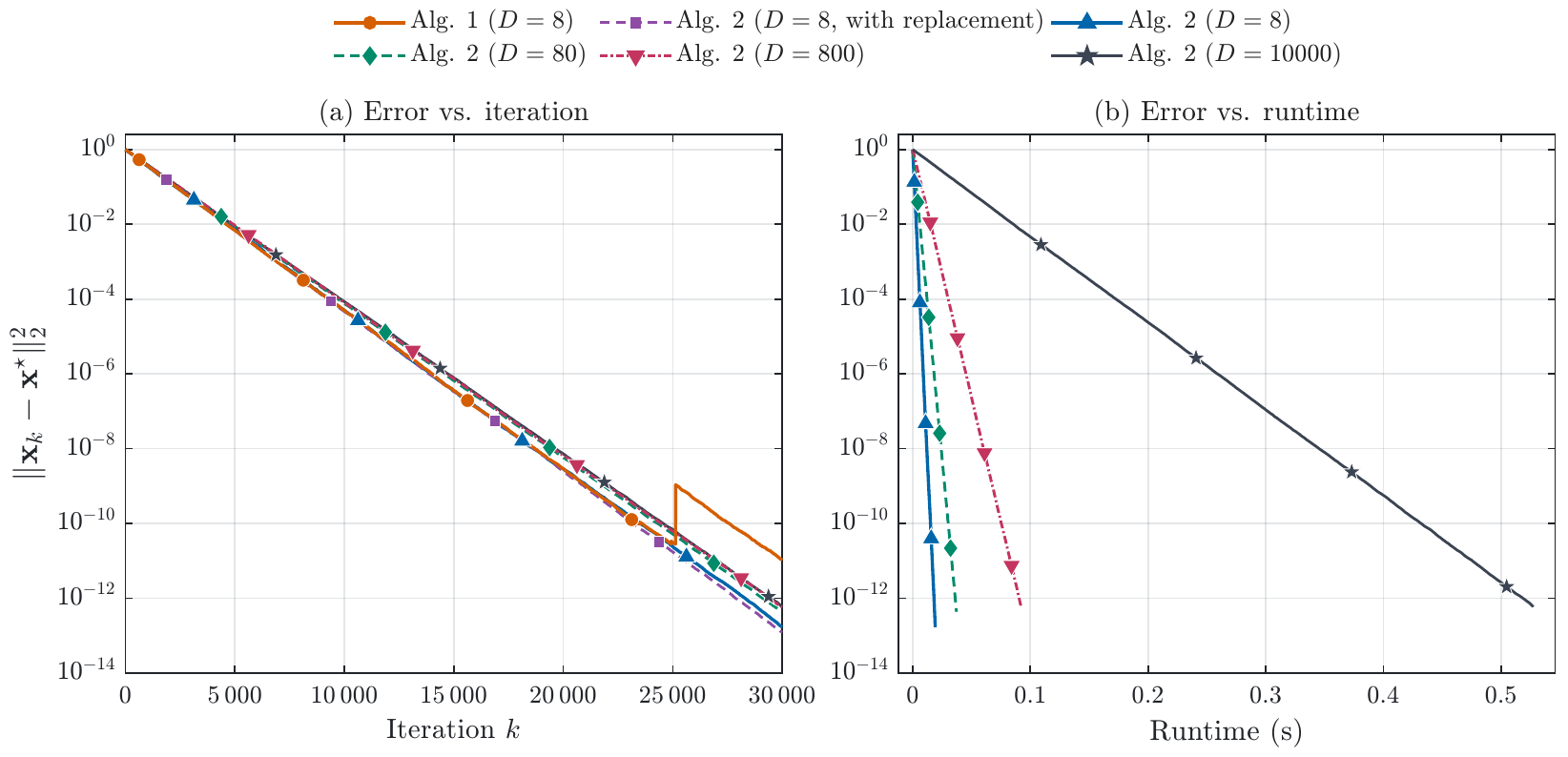}
    \caption{\emph{Convergence of QRK} with $m=10000$, $n=100$, $\beta=0.125$
and $q=0.5$, where (a) shows the curves of ``error v.s. iteration,''  (b) shows the curves of ``error v.s. runtime.'' In the experiments, we let $\cC$ be a size-$(\beta m)$ uniform subset of $[m]$ and i.i.d. draw the nonzero $\epsilon_i$       from ${\rm Unif}([-10,10])$.
The squared errors are taken as the (pointwise) \emph{median} over $40$
independent trials.}
    \label{fig:exp1}
\end{figure}

 The main aim of our first experiment is to demonstrate the benefits of using a fixed family of small quantile subsets. To this end, we compare the convergence of different QRK algorithms: (i) the curve ``Alg. 1 ($D=8$)'' is for Algorithm \ref{alg:original} using sampling with replacement; (ii) the curves labeled ``Alg. 2 ($D=*$)'' are for Algorithm \ref{alg:fixed} with $\cI_j$'s constructed from a uniform partition;\,\footnote{When $D=800$, we construct $\{\cI_j\}_{j=1}^{12}$
   from a uniform size-$800$ partition
of $[9600]$, leaving the remaining $400$ measurements unused for
quantile computation.} (iii) the curve ``Alg. 2 ($D=8$, with replacement)'' is for Algorithm \ref{alg:fixed} with $\{\cI_j\}_{j=1}^{1250}$ being   independent multisets, each consisting of $8$ elements i.i.d. drawn from ${\rm Unif}([m])$. Further experimental details are given in the caption of Figure \ref{fig:exp1}.

As shown in Figure \ref{fig:exp1}(a), Algorithm \ref{alg:fixed} exhibits similar contraction rates across all choices of $D$, which is consistent with the absence of $D$ in $\gamma$ in Theorem \ref{thm:mainconvergence}. On the other hand, Figure \ref{fig:exp1}(b) confirms that Algorithm \ref{alg:fixed} with smaller $D$ runs much faster. Specifically,  to complete $30000$ iterations, Algorithm \ref{alg:fixed} with $D=8$ uses approximately $0.02$s while the Algorithm \ref{alg:fixed} with $D=10000$ (which reduces exactly to the QRK analyzed in \cite{haddock2022quantile}) uses approximately $0.53$s. This demonstrates the benefit of using a small subsample size.

Yet our main contribution is to propose to use \emph{fixed} quantile subsets and 
establish infinite-horizon convergence under a logarithmic subsample size, which is not possible for   the original QRK using \emph{fresh} quantile subsets. We shall note that the benefit of using \emph{fixed}  quantile subsets can also be demonstrated by Figure \ref{fig:exp1}(a). Specifically, Algorithm \ref{alg:original} with $D=8$ exhibits an error jump at around the $25000$-th iteration, while our Algorithm \ref{alg:fixed} with $D=8$ maintains linear convergence, although we refer readers to Figure \ref{fig:qrk-intro} for a more dedicated illustration of this phenomenon.

\subsection{Dependence of the Subsample Size on $m$ and $\beta$} \label{sec:exp2}
\begin{figure}[ht!]
    \centering
    \includegraphics[width=0.85\linewidth]{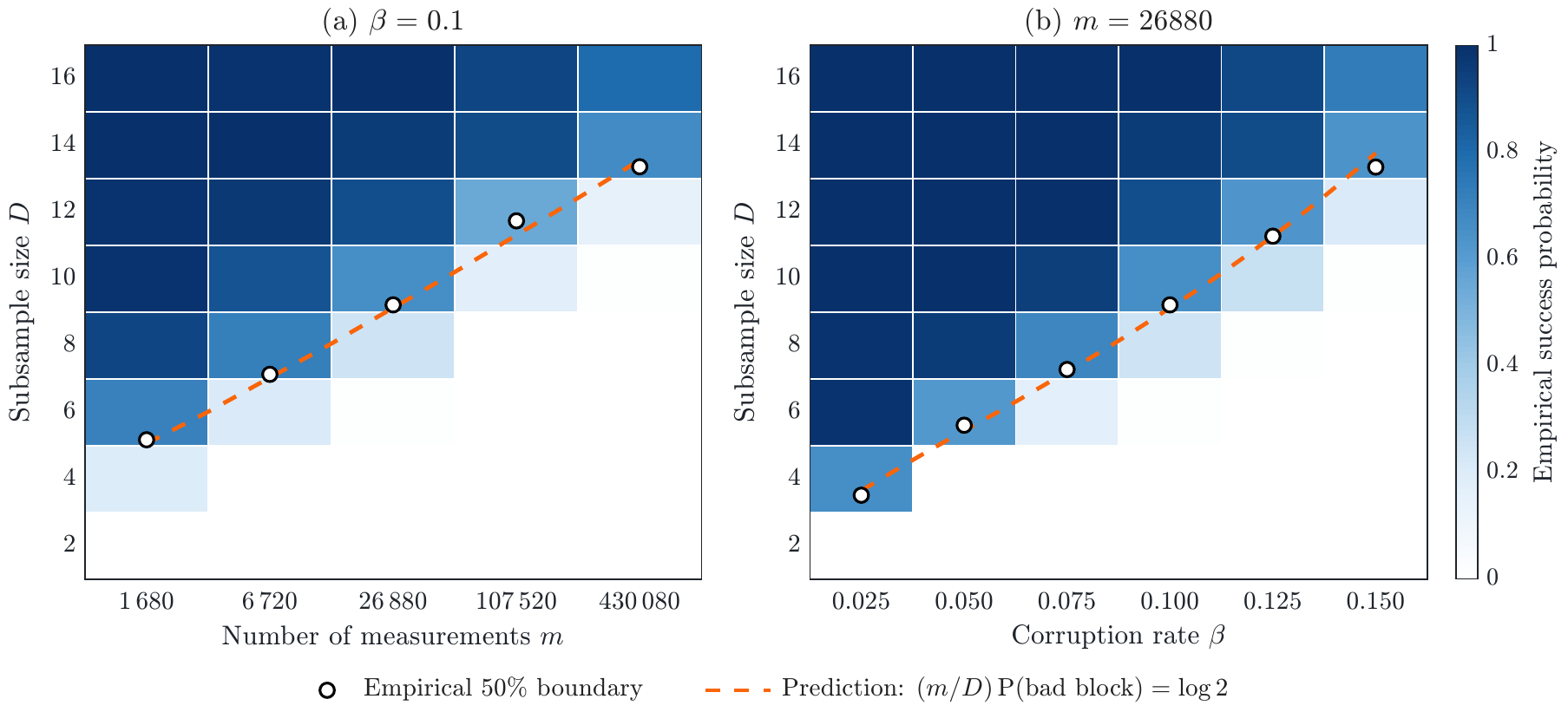}
    \caption{\emph{Empirical success probabilities of Algorithm \ref{alg:fixed}}
with a uniform size-$D$ partition and $q=0.5$. (a) shows the dependence of $D$ on $m$ under a fixed $\beta = 0.1$, whereas (b) shows the dependence of $D$ on $\beta$ under a fixed $m=26880$. In the experiments, we set $n=100$, $q=0.5$ and test $D\in \{2,4,6,8,10,12,14,16\}$. Also, $\cC$ is a uniform size-$(\beta m)$ subset of $[m]$, and the nonzero $\epsilon_i$'s are i.i.d. drawn from ${\rm Unif}([-10,-1]\cup[1,10])$.}
    \label{fig:exp2}
\end{figure}

The major theoretical finding of this paper is that the proposed Algorithm \ref{alg:fixed} with a uniform size-$D$ partition requires $D\asymp \frac{\log m}{\log (1/\beta)}$ to achieve infinite-horizon linear convergence. Our second experiment seeks to validate the dependence of the subsample size $D$ on $m$ and $\beta$. Specifically, we test the performance of Algorithm \ref{alg:fixed} with different $D$ in solving corrupted linear systems with different $(m,\beta)$; see the detailed experimental designs in the caption of Figure \ref{fig:exp2}.

The empirical success probability is estimated from $100$ independent trials. We run $60000$ iterations for each trial and declare a trial successful if
\begin{align}\label{succsscri}
    \|\bx_{60000} - \bx^\star\|_2^2\le 10^{-10},\qquad \max_{j\in [B]}\tau_j(\bx_{60000}) \le 10^{-5},
\end{align} 
where $\tau_j(\bx_{60000})$ denotes the $q$-quantile of the residuals over $\cI_j$, as with the notation in Algorithm \ref{alg:fixed}. In Appendix \ref{app:justify},
we show that, under the present experimental setting, 
\eqref{succsscri} guarantees that Algorithm \ref{alg:fixed}
will never project onto a corrupted row   over all subsequent iterations.

Based on the empirical success probabilities, we further determine the empirical $50\%$ success boundaries by linear interpolation between consecutive tested values
of $D$, as indicated by the white circles.
The results in Figure \ref{fig:exp2} confirm that larger $D$ is required in Algorithm \ref{alg:fixed} under larger $m$ or larger $\beta$, which is consistent with the optimal order $\frac{\log m}{\log(1/\beta)}$ identified by our theory.

Furthermore, in Appendix~\ref{app:prediction}, we derive a
prediction curve that is of order $\frac{\log m}{\log(1/\beta)}$ for the $50\%$ success boundaries, as indicated by the orange dashed curves.
Interestingly, the predicted boundaries agree closely with their
empirical counterparts. 


\subsection{An Application to X-Ray Tomography} \label{sec:exp3}
Finally, we demonstrate the effectiveness of the proposed QRK algorithm in an application to X-ray tomography, where we seek to reconstruct a two-dimensional cross-section of a walnut from experimentally measured X-ray projections \cite{hamalainen2015tomographic}.

We consider the reconstruction of an $82\times 82$ image from an $82\times 120$ sinogram, whose rows and columns correspond to $82$ detector channels and $120$ projection angles, respectively. Vectorizing the image and the sinogram yields a linear system with $n=82^2=6724$ unknowns and $m=82\times120=9840$ measurements. In addition to the measurement matrix $\bA\in \R^{9840\times 6724}$ and the vectorized sinogram $\bb\in\R^{9840\times 1}$, the dataset \cite{hamalainen2015tomographic} also provides a high-resolution image reconstructed from $1200$ projections via filtered back-projection. We downsample this image to $82\times82$ pixels and use its vectorization as our  reference image $\bx_{\rm ref}\in\R^{6724}$.

To simulate persistent detector faults (as $\bm{\epsilon}$ in (\ref{corruptedls})), we add a constant offset $c$ to the measurements collected by the $30$-th and $60$-th detector channels across all $120$ projection angles, resulting in a corruption level of $\beta=\frac{1}{41}\approx 2.44\%$. Here, we set $c$ to be the difference between the $95$-th and $5$-th percentiles of the entries of the original sinogram. We then normalize each row of $\bA$ to have unit $\ell_2$ norm and rescale the corresponding measurement accordingly, so that Algorithm \ref{alg:fixed} can be applied directly.

We pause to emphasize that this experiment goes beyond our theory. First,  $\bA$ does not satisfy Assumption \ref{assump:spectral} for any $q\in(0,1)$, since $\frac{qm}{2}<\frac{m}{2}=4920<n$ and hence any submatrix of $\bA$ consisting of $\frac{m}{2}$ rows has a nontrivial null space. Second,  we directly use the measured sinogram which may already contain measurement noise prior to the introduction of sparse corruptions. In other words, the underlying model reads $\bb = \bA\bx_{\rm ref}+\bm{\nu}+\bm{\epsilon}$ where $\bm{\nu}$ is a possibly dense noise vector. 

\begin{figure}[ht!]
    \centering
    \includegraphics[width=0.85\linewidth]{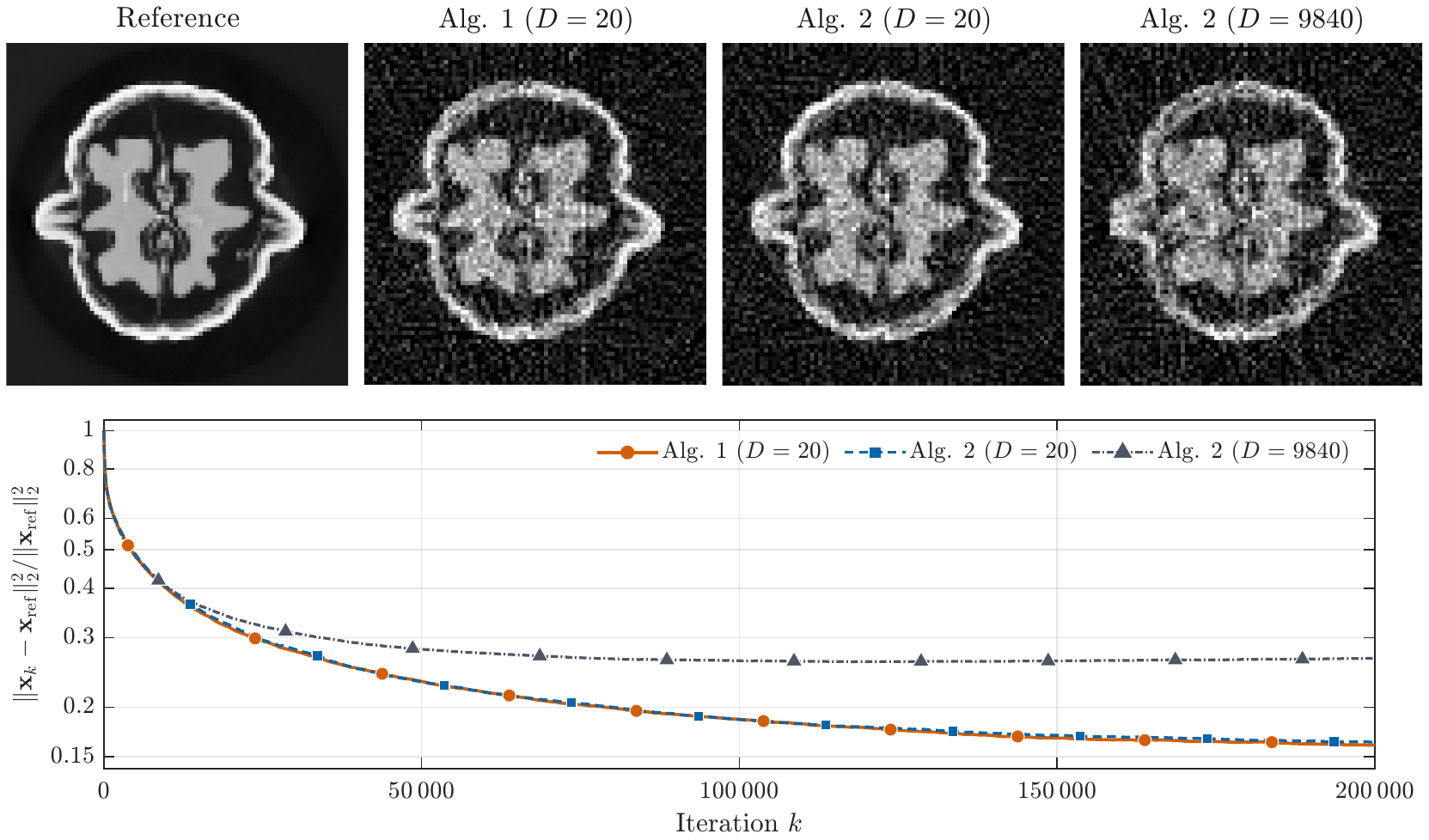}
    \caption{\emph{Image reconstruction from measured X-ray
tomography data of a walnut under detector faults.}
We set $q=0.8$ and $\bx_0=\bm{0}$ for all three algorithms.
The top row shows the reference image adapted from
\cite{hamalainen2015tomographic} and the reconstructed images
after $200000$ iterations in the first trial.
The bottom panel shows the relative squared reconstruction error
$\|\bx_k-\bx_{\rm ref}\|_2^2/\|\bx_{\rm ref}\|_2^2$
versus the iteration number, taken as the pointwise \emph{median} 
over $20$ independent trials.}
    \label{fig:exp3}
\end{figure}

We compare Algorithm \ref{alg:original} and \ref{alg:fixed} with $D=20$ and the full-sample QRK (Algorithm \ref{alg:fixed} with $D=9840$). 
Further experimental details are given in the caption of
Figure \ref{fig:exp3}. As shown in Figure \ref{fig:exp3},  Algorithms \ref{alg:original}
and \ref{alg:fixed} with the small subsample size $D=20$ yield visually similar reconstructed images, with their error curves almost coinciding throughout the entire
run. Interestingly, the two small-$D$ QRK algorithms outperform the
computationally demanding full-sample QRK in this experiment. One possible
explanation is that the randomness in the subsampled quantiles
allows QRK with $D=20$ to occasionally accept some measurements with large
residuals that are informative nonetheless.

\section{Concluding Remarks}\label{sec:conclusion}
In this work, we proposed a simple modification of QRK that achieves
infinite-horizon linear convergence with a logarithmic subsample size.
The main idea is to compute the quantiles using a fixed family of
quantile subsets constructed from a uniform partition of the
measurements. By establishing matching upper and lower bounds,
we further identified the optimal order of the subsample size for
the proposed algorithm as $\frac{\log m}{\log(1/\beta)}$.
Numerical simulations corroborate our theoretical findings, and
an application to X-ray tomography demonstrates the effectiveness
of the proposed algorithm beyond the scope of our theory.

There are several interesting directions for future research. First, the idea of using a fixed family of quantile subsets may also 
be useful for other variants of QRK, such as block QRK 
\cite{cheng2023block}, double quantile QRK 
\cite{battaglia2026quantile2} and QRK for corrupted tensor linear 
systems \cite{castillo2025quantile}. We believe that, with a suitable 
construction of the quantile subsets and using similar techniques, one can also establish 
infinite-horizon linear convergence with a logarithmic subsample 
size for these variants. Second, our theoretical analysis focuses on a uniform partition 
of $[m]$. Yet, as observed in Figure \ref{fig:exp1}(a), Algorithm 
\ref{alg:fixed} exhibits similar convergence behavior when the 
$\cI_j$'s are   constructed by uniform sampling with replacement. 
It remains open whether our theoretical guarantees extend to this sampling scheme and, more generally, to other constructions of the fixed quantile subsets. Moreover, our numerical results further motivate two interesting questions. 
In the X-ray tomography experiment in Figure \ref{fig:exp3}, 
both small-$D$ QRK algorithms  achieve lower reconstruction 
errors than the full-sample QRK. It would be interesting to compare 
subsampled QRK  and full-sample QRK in a broader range of 
real-data applications and understand when and why subsampling 
can improve the reconstruction accuracy. Finally, the theoretical prediction derived in Appendix 
\ref{app:prediction} agrees remarkably well with the empirical 
$50\%$ success boundaries in Figure \ref{fig:exp2}. This motivates 
us to ask whether one can rigorously establish a sharp phase 
transition theory in the subsample size $D$ for the infinite-horizon 
linear convergence of Algorithm \ref{alg:fixed} under 
a normalized Gaussian measurement matrix $\bA$.

\subsection*{Acknowledgment}
The work of JL and DN was supported by NSF DMS 2408912 and 2522495. 
\subsection*{Disclosure of AI Usage}
The authors led the  development of the research, including the research idea, algorithm, theoretical results, and proofs. All writing was done by the authors. OpenAI's ChatGPT (GPT-6.1 and earlier models) was used to assist with some proofs  (identifying  Lemmas \ref{lem:maximal} and \ref{lem:negative} that allow for simpler proofs of Theorems \ref{thm:maininprob} and \ref{thm:lower1}), and to generate code for the numerical simulations. The authors take full responsibility for the final paper. 

\appendix

\section{Justification of the Success Criterion in Figure \ref{fig:exp2}}\label{app:justify}

We show that, under the experimental setting in Section \ref{sec:exp2}, once \eqref{succsscri} holds, Algorithm \ref{alg:fixed} will never project onto a corrupted row over all subsequent iterations. To see this, recall that $q=0.5$, $D$ is even and $|\epsilon_i|\ge 1$ for all $i\in\cC$. For any $\bx$ satisfying $\|\bx-\bx^\star\|_2\le 10^{-5}$, since the rows of $\bA$ have unit $\ell_2$ norms, we have $|\ba_i^\top\bx-b_i|\le \|\bx-\bx^\star\|_2\le 10^{-5}$ if $i\notin\cC$ and $|\ba_i^\top\bx-b_i|\ge |\epsilon_i|-\|\bx-\bx^\star\|_2>10^{-5}$ if $i\in\cC$.  
Consequently, since $\tau_j(\bx)$ is the $\frac{D}{2}$-th smallest absolute residual over $\cI_j$, we have
\begin{align}\label{equivgoodblock}
    \tau_j(\bx)\le 10^{-5}\quad\Longleftrightarrow\quad
    |\cC\cap\cI_j|\le \frac{D}{2},\qquad \forall j\in[B].
\end{align}
Suppose that \eqref{succsscri} holds. Applying \eqref{equivgoodblock} to $\bx=\bx_{60000}$ yields $|\cC\cap\cI_j|\le \frac{D}{2}$ for all $j\in[B]$. Since the $\cI_j$'s are fixed, whenever $\|\bx_k-\bx^\star\|_2\le 10^{-5}$, we have $\max_{j\in[B]}\tau_j(\bx_k)\le 10^{-5}$ and hence Algorithm \ref{alg:fixed} can only project onto an uncorrupted row or leave $\bx_k$ unchanged. In either case, we have
\(
    \|\bx_{k+1}-\bx^\star\|_2\le \|\bx_k-\bx^\star\|_2\le 10^{-5}.\)
The claimed result follows by induction over $k\ge 60000$.
 
\section{Derivation of the Prediction Curves in Figure \ref{fig:exp2}} \label{app:prediction} 

Under the experimental setting in Section \ref{sec:exp2}, we call $\cI_j$ a \emph{bad block} if $N_j:=|\cC\cap\cI_j|>\frac{D}{2}$. As shown in Equation (\ref{equivgoodblock}) in Appendix \ref{app:justify}, conditioning on the first condition in \eqref{succsscri}, the second condition is equivalent to the absence of bad blocks. We shall report that, among all the trials in Figure \ref{fig:exp2},   the first condition in \eqref{succsscri} is also satisfied whenever there is no bad block. This motivates us to approximate the success probability by \emph{the probability of having no bad block.} 

Since $\{\cI_j\}_{j=1}^B$ forms a uniform size-$D$ partition of $[m]$, we have $N_j\sim{\rm Hypergeom}(m,\beta m,D)$ for each $j\in[B]$. Thus, the probability of a single block being bad is given by
\begin{align}
    p_{\rm bad}:=\PP\left(N_j>\frac{D}{2}\right)
    =\sum_{\ell=D/2+1}^{D}
    \frac{\binom{\beta m}{\ell}\binom{(1-\beta)m}{D-\ell}}{\binom{m}{D}}.\nonumber
\end{align}
Let $Z:=\sum_{j=1}^B\mathbbm{1}\{N_j>\frac{D}{2}\}$ be the number of bad blocks and let \begin{align}
    \lambda:=\E Z=Bp_{\rm bad}=\frac{m}{D}p_{\rm bad}.\label{definelam}
\end{align} By a union bound and the negative association property in Lemma \ref{lem:negative} (as in \eqref{negaproperty}), we have
\(
    1-\lambda\le \PP(Z=0)\le (1-p_{\rm bad})^B\le \exp(-\lambda),\)
which suggests that the phase transition occurs when $\lambda$ is of constant order.
To further predict the $50\%$ success boundaries, we approximate the distribution of $Z$ by a Poisson distribution with mean $\lambda$, yielding $\PP(Z=0)\approx\exp(-\lambda)$. Equating $\exp(-\lambda)$ to $0.5$, we arrive at the following equation for predicting the critical subsample size $D$:
\begin{align}\label{eq:prediction}
    \frac{m}{D}  p_{\rm bad}=\log 2.
\end{align}
For each pair $(m,\beta)$ in Figure \ref{fig:exp2}, we numerically solve \eqref{eq:prediction} by linearly interpolating $\log\lambda$ between consecutive tested values of $D$, yielding the orange dashed curves in Figure \ref{fig:exp2}.

Finally, we note that the critical subsample size predicted by
\eqref{eq:prediction} is of order $\frac{\log m}{\log(1/\beta)}$. To see this, suppose
that $D\le \beta m/2$ and $\beta\le\beta_0<1/4$ for some absolute
constant $\beta_0$ (both hold throughout our experiments), then we have 
\begin{align}
    \left(\frac{\beta}{2}\right)^D
    \stackrel{(a)}{\le} \PP(N_j=D)
    \le p_{\rm bad}
    \stackrel{(b)}{\le} \binom{D}{D/2}\beta^{D/2}
    \le (4\beta)^{D/2},\nonumber
\end{align}
where $(a)$ follows as in the proof of Theorem \ref{thm:lower1},
and $(b)$ follows by a union bound over all size-$(D/2)$ subsets
of $\cI_j$, each fully corrupted with probability at most
$\beta^{D/2}$. By using (\ref{definelam}),
\[
    \log m-\log\lambda
    =\log D+\log(1/p_{\rm bad})
    \asymp D\log(1/\beta),
\]
which yields the claimed order upon setting $\lambda=\log 2$ as in (\ref{eq:prediction}).

\bibliography{libr}
\bibliographystyle{plain}

\end{document}